\documentclass[11pt]{article}
    
    \usepackage{amsmath,amssymb,amsthm}
    \usepackage{bm}
    \usepackage{commath}
    \usepackage{mathrsfs}
    \usepackage{authblk}
    \usepackage{url}
    \usepackage{pgfplots}

    \usepackage{graphicx} % Required for inserting images
    
    \usepackage{enumitem} % To delete prior to submission?

    \usepackage{algorithm}
    \usepackage{algpseudocode}
    
    \usepackage[margin=1in]{geometry}
    
    \usepackage[
        colorlinks,
        linkcolor={red!50!black},
        citecolor={blue!50!black},
        urlcolor={blue!80!black}
    ]{hyperref}
    \usepackage{cleveref}

    \usepackage{subcaption}
    \newtheorem{theorem}{Theorem}[section]
    \numberwithin{equation}{section}

    \newtheorem{corollary}[theorem]{Corollary}
    \newtheorem{remark}[theorem]{Remark}
    \newtheorem{lemma}[theorem]{Lemma}

    \usepackage[textsize=small]{todonotes}
    \newcommand{\R}{\mathbb{R}}
    \newcommand{\Chi}{\mathrm{X}}
    \newcommand{\mathds}{\mathchoice
    {\mathrm{1\mskip-4mu l}}
    {\mathrm{1\mskip-4mu l}}
    {\mathrm{1\mskip-4.5mu l}}
    {\mathrm{1\mskip-5mu l}}}
    \newcommand{\llbracket}{[\![}
    \newcommand{\rrbracket}{]\!]}

    \title{Duality Framework for the Double Obstacle Problem: \\ Analysis and Numerics\thanks{This work is partially supported by the Office of Naval Research under Award No. N00014-24-1-2147, the National Science Foundation under Grant DMS-2408877, and the Air Force Office of Scientific Research under Award No. FA9550-22- 1-0248.}}
    \author[1]{Javier A. Almonacid\thanks{Email: \texttt{jalmonac@gmu.edu}}}
    \author[1]{Harbir Antil\thanks{Email: \texttt{hantil@gmu.edu}}}	
    \author[1]{Felipe P\'erez\thanks{Email: \texttt{fperezsi@gmu.edu}}}
    \date{} 
    \affil[1]{\small{Department of Mathematical Sciences and the Center for Mathematics and Artificial Intelligence (CMAI), George Mason University, Fairfax, VA 22030, USA.}}
    
\begin{document}

\maketitle

\vspace{-1.5cm}

\begin{abstract}
We develop a convex duality framework for the double obstacle problem and its
Crouzeix--Raviart discretization. We derive the Fenchel dual problem and prove strong
duality without any regularity assumption. If $\Delta u\in L^2(\Omega)$, the dual
problem can be posed on $H(\operatorname{div};\Omega)$ through an explicit functional
that switches pointwise between the two obstacles. The primal-dual gap then equals a
combined primal-dual error, which yields a computable a posteriori error estimator. At the discrete level, discrete strong duality holds, and the discrete dual solution is recovered
elementwise from the discrete primal solution. We prove an a priori error estimate
under fractional regularity that requires no separation of the obstacles. Numerical
experiments in two and three dimensions, based on a primal-dual active set solver and
adaptive mesh refinement, confirm the theoretical results.

\end{abstract}



\section{Introduction}
Let $\Omega\subset\mathbb{R}^d$ ($d\in \{2,3\}$) be a bounded polyhedral Lipschitz domain. Given a force $f\in L^2(\Omega)$, Dirichlet data $u_D\in H^{1/2}(\partial\Omega)$ and two obstacles $\chi\leq \xi$, the double obstacle problem seeks the minimizer of the Dirichlet energy
\begin{equation}\label{Primal_problem_int}
I(v) = \frac{1}{2} \|\nabla v\|^2_{L^2(\Omega)} - (f, v)_{\Omega}
\end{equation}
over all functions in $H^1(\Omega)$ that satisfy the Dirichlet boundary condition and lie between the two obstacles almost everywhere in $\Omega$. We denote this admissible set by $K$, which is defined precisely in Section~\ref{sec:double_obstacle}. In continuum mechanics, the elasto-plastic torsion of a cylindrical bar leads
to the minimization of \eqref{Primal_problem_int} with a constant load $f\equiv c>0$ over
$\{v\in H^1_0(\Omega): |\nabla v|\le 1\}$. For constant $f$, and on smooth
convex domains, this problem is equivalent to the double obstacle problem with
$\chi=-\operatorname{dist}(\cdot,\partial\Omega)$ and
$\xi=\operatorname{dist}(\cdot,\partial\Omega)$
\cite[Thm.~1 and Rem.~(A)]{BrezisSibony1971}. Since $c>0$, the solution is positive and only the upper obstacle can be active. Double obstacle problems also arise in phase-field models with a double-well potential with infinite walls, which confines the order parameter to $[-1,1]$: for the
Allen--Cahn equation with the obstacle potential, each implicit time step
requires the solution of a double obstacle problem with constant obstacles
$\pm1$ and an additional zero order term \cite[\S4.2]{BlEl93} (see also \cite{BlankGarckeSarbuStyles2013}). Double obstacle problems also arise in stochastic control, as the value
functions of stochastic games with stopping times \cite{Friedman1973}. In
such a game, two players observe a diffusion process in $\Omega$, and the
game ends as soon as one of them stops the process or it leaves $\Omega$:
one player seeks to minimize the outcome and pays the upper obstacle $\xi$
upon stopping, while the other seeks to maximize it and receives the lower
obstacle $\chi$, and a running payoff $f$ accumulates until the game ends.
When both players are allowed to stop anywhere in $\overline{\Omega}$, the value
of the game solves an elliptic double obstacle problem, and the two contact
sets are precisely the regions where each player should stop
\cite[Thm.~4.2]{Friedman1973}. For a suitably scaled Brownian motion and a zero discount coefficient, this
is exactly problem \eqref{Primal_problem_int}, with boundary data $u_D=\chi=\xi$ on
$\partial\Omega$.

Existence, uniqueness and the variational inequality characterization of the one- and two-sided obstacle problems are presented in \cite{KinderlehrerStampacchia80,Rodrigues87}, including the regularity of the solution and of the free boundaries $\partial\{u=\chi\}$ and $\partial\{u=\xi\}$. A central regularity tool is the Lewy-Stampacchia inequality, which bounds the residual $f+\Delta u$ pointwise in terms of the data; its bilateral version is due to Mokrane and Murat \cite{MokraneMurat04}. This inequality provides sufficient conditions on the data for $\Delta u\in L^2(\Omega)$, which is precisely the regularity under which the dual problem can be posed on $H(\operatorname{div};\Omega)$ so that the error identity holds. The a posteriori upper bound itself requires no regularity.

 For the single obstacle problem, Falk \cite{Falk74} proved the optimal rate $\mathcal{O}(h)$ in the $H^1$ norm for piecewise affine conforming elements when $u\in H^2(\Omega)$. Nonconforming and discontinuous Galerkin methods for variational inequalities with a single obstacle were analyzed by Wang et al. \cite{WangHanCheng10}, where they also obtained the optimal rate when the solution and the obstacle belong to $H^2(\Omega)$. For the double obstacle problem, Wang \cite{Wang13} established optimal a priori estimates for a family of DG schemes under $u,\chi,\xi\in H^2(\Omega)$. Although it is not stated as a hypothesis, the proof sorts the elements into those that meet at most one of the two contact sets, which tacitly requires the contact sets to be at a positive distance from each other (in particular, the obstacles cannot touch inside $\Omega$) and the mesh size to be smaller than this distance. A Lagrange multiplier formulation for the single obstacle problem by mixed and stabilized finite element methods, with a priori and a posteriori analyses, is studied in \cite{GustafssonStenbergVideman17}. Carstensen and K{\"o}hler \cite{CarstensenKoehler17} studied the single obstacle problem using a Crouzeix--Raviart nonconforming finite element method with an a priori and a posteriori analysis. Although we work in the same Crouzeix--Raviart space, the two discretizations differ: in \cite{CarstensenKoehler17} the obstacle constraint is imposed on the facet means of the discrete function, whereas here it is imposed on its element means. This choice is what turns a problem on the Raviart--Thomas space into the exact discrete dual problem, so that discrete strong duality holds and the discrete flux is recovered elementwise from the discrete primal solution and its multiplier.

A posteriori error control for the double obstacle problem is more delicate than for the unconstrained Poisson problem since $\Delta u_h+f$ is not a reliable error indicator in the contact region. Chen and
Nochetto \cite{ChenNochetto00} developed a residual type estimator via an interpolation operator that preserves positivity and requires minimum regularity for the single obstacle, proved both lower and upper bounds and, for the double obstacle problem, defined the corresponding estimators and proved the upper bound. Veeser \cite{Veeser01} proved reliability and local efficiency of residual estimators for the single obstacle. Pointwise and fully localized estimators were obtained by Nochetto et al. \cite{NochettoSiebertVeeser03,NochettoSiebertVeeser05}. Braess \cite{Braess05} reformulated the residual analysis using a discrete Lagrange
multiplier, a viewpoint closely related to ours, since the multiplier is also the object our dual functional
encodes. For averaging-type estimators, Bartels and Carstensen \cite{BartelsCarstensen04} showed that the distance of the discrete gradient to any continuous piecewise-affine approximation is a reliable energy-error bound, and discontinuous Galerkin and nonconforming versions of the residual estimators were derived in \cite{CarstensenKoehler17b,CarstensenKoehler17,GudiPorwal14,WangHanEichholzCheng15}. For all these methods, the reliability bound contains a constant that is not explicitly known, except for Carstensen and Köhler \cite{CarstensenKoehler17b,CarstensenKoehler17} who obtained guaranteed two-sided bounds with explicit constants for conforming, Crouzeix--Raviart, and mixed discretizations. An equilibrated flux estimator for the single obstacle was developed by Weiss and Wohlmuth \cite{WeissWohlmuth10}. For the double obstacle, Repin and Valdman \cite{ReVa18} derived error identities that relate a combined error measure to the duality gap; however, a discretization of the double obstacle problem with discrete strong duality, an explicit flux reconstruction and a corresponding a priori analysis has not been developed. 

Finally, Bartels and Kaltenbach \cite{BartelsKaltenbach25b} studied the single obstacle problem within the Fenchel duality framework that this paper follows, with an a priori and a posteriori analysis. The benefit of this technique is that it produces primal-dual gap error estimators whose reliability constant for the energy error equals one. This work follows the Fenchel dual approach developed by Bartels and Milicevic \cite{BartelsMilicevic20} and by Bartels \cite{Bartels21}, who observed that the Crouzeix--Raviart/Raviart--Thomas pairing is a natural discrete setting because of the orthogonality relation between these two spaces \cite{BartelsWang21}. A technique to recover the solution of the dual problem, using the solution of the primal problem at no extra cost, was developed by Marini \cite{Marini85}; Bartels and Kaltenbach \cite{BartelsKaltenbach23,BartelsKaltenbach24} turned this into a systematic procedure for the a priori and a posteriori error analysis of convex
minimization problems, which has since been applied to the $p$-Dirichlet problem \cite{Kaltenbach24}, the variable-exponent Dirichlet problem \cite{BalciKaltenbach25}, total-variation minimization \cite{BartelsKaltenbach26}, the scalar Signorini problem \cite{BartelsGudiKaltenbach25}, the single obstacle problem \cite{BartelsKaltenbach25b}, a problem with gradient constraints \cite{AntilBartelsKaltenbachKhandelwal25}, the optimal insulation problem \cite{AntilKaltenbachKirk26}, and flux-constrained Darcy flow in porous media \cite{AntilKirkPerez26}.

\paragraph{Contributions.} This work develops the duality framework for the double obstacle problem and its Crouzeix--Raviart/ Raviart--Thomas discretization. Specifically:
\begin{enumerate}
    \item We derive the Fenchel dual problem of the double obstacle problem in two forms. Without any regularity assumption, the dual problem is posed in $(L^2(\Omega))^d$, strong duality holds, and the unique dual solution is $\nabla u$ (Theorem~\ref{thm:cts_duality_free_regularity}). If $\Delta u\in L^2(\Omega)$, the dual problem can be posed in $H(\operatorname{div};\Omega)$ with an explicit functional $D$ whose pointwise value switches between the two obstacles (Theorem~\ref{thm:cts_duality}). The bilateral Lewy-Stampacchia inequality of Mokrane and Murat \cite{MokraneMurat04} (Theorem~\ref{thm:lewy-stampachhia}) provides sufficient conditions on the data for $\Delta u\in L^2(\Omega)$.
    \item If $\Delta u\in L^2(\Omega)$, we show that the primal-dual gap $\eta_{\rm gap}^2(v,y):=I(v)-D(y)$ equals the sum of the primal error $I(v)-I(u)$ and the dual error $D(z)-D(y)$ for every $v\in K$ and every $y\in H(\operatorname{div};\Omega)$ (Theorem~\ref{thm:primal-dual-error-identity}). The estimator $\eta_{\rm gap}$ is computable, contains no unknown constant, and its local contributions are non-negative. The upper bound for the energy error holds without the regularity assumption $\Delta u\in L^2(\Omega)$ (Corollary~\ref{cor:upper_bound_no_regularity}).
    \item For the primal problem, we impose the obstacle constraints on element means of Crouzeix--Raviart functions. The discrete obstacles $\Pi_h\Pi_h^{\mathrm{cr}}\chi$ and $\Pi_h\Pi_h^{\mathrm{cr}}\xi$ guarantee the admissibility of the Crouzeix--Raviart interpolant of $u$ (Lemma~\ref{lem:admissibility_interpolant}). We prove the existence of discrete Karush–Kuhn–Tucker (KKT) multipliers (Lemma~\ref{lem:KKT}), show that a problem on the lowest order Raviart--Thomas space is the corresponding discrete dual problem for which discrete strong duality holds, and give an explicit elementwise formula for a discrete dual solution (Theorem~\ref{lem:discrete_strong_duality}).
    \item We prove an a priori error estimate (Theorem~\ref{thm:disc-apriori}) under $u\in H^{1+s}(\Omega)$, $s\in (\frac12,1]$, and $\xi-u,u-\chi\in H^{1+t}(\Omega)$, $t\in [0,1]$. The estimate is computed using only complementarity relations on the elements cut by the contact set, so that no separation of the obstacles is required. This yields the rate $h^{\text{min}\{s,(1+t)/2\}}$ for the discrete primal error (Corollary~\ref{cor:dcr_apriori}).
    \item We solve the discrete problem with a primal-dual active set method, introduce a local flux correction that removes the influence of $f-\Pi_hf$ on the estimator, and present numerical experiments in two and three dimensions, including adaptive mesh refinement.
\end{enumerate}

\paragraph{Outline.} Section~\ref{sec:preliminaries} collects notation and finite element tools. Section~\ref{sec:double_obstacle} contains the continuous duality theory, the a posteriori identity and the regularity discussion. Section~\ref{sec:discrete_problem} treats the discrete problem and the convergence rate, and Section~\ref{sec:numerical_experiments} the numerical experiments.

\section{Preliminaries}\label{sec:preliminaries}

Let $\Omega\subset\mathbb{R}^d$ ($d\in \{2,3\}$) be a bounded polyhedral Lipschitz domain, and let $\{\mathcal{T}_h\}_{h>0}$ be a shape-regular family of conforming simplicial meshes. Denote by $\mathcal{S}_h=\mathcal{S}_h^i\cup\mathcal{S}_h^{\partial}$ the set of facets (interior/boundary), by $h_T=\operatorname{diam} T$ and $h=\max_T h_T$ the local and global mesh sizes, by $x_S$ the barycenter of $S$ and by $\langle v\rangle_S=|S|^{-1}\int_S v\,ds,\langle v\rangle_T=|T|^{-1}\int_T v\,dx$ the facet/element averages.

\subsection{Broken polynomial spaces}
For $k\in\mathbb{N}_0$, $k\geq 0$ and $T\in\mathcal T_{h}$ (resp. $S \in \mathcal{S}_h$), let $\mathbb{P}^{k}(T)$ (resp. $\mathbb{P}^{k}(S)$) be the
space of polynomials of total degree at most $k$ on $T$ (resp. $S$). The
corresponding broken polynomial spaces are
\begin{align*}
  \mathcal{L}^{k}(\mathcal T_{h})
  \;&:=\;\{v_{h}\in L^{\infty}(\Omega)\;:\;v_{h}|_{T}\in\mathbb{P}^{k}(T)
     \text{ for all }T\in\mathcal T_{h}\}.
\end{align*}
We define broken polynomial spaces on collections of facets analogously, with the obvious modifications.
Vector- and matrix-valued analogues 
are defined component-wise.
For $q_{h}\in\mathcal{L}^{k}(\mathcal T_{h})$, $k\in\mathbb{N}_{0}$, and
$S\in\mathcal S_{h}$, the \emph{jump} of $q_{h}$ across $S$ is
\begin{equation*}
  \llbracket q_{h}\rrbracket_{S}
  \;:=\;\begin{cases}
    q_{h}|_{T_{+}}-q_{h}|_{T_{-}}
    & \text{if } S\in\mathcal S_{h}^{i},\ \partial T_{+}\cap\partial T_{-}=S,\\
    q_{h}|_{T}
    & \text{if } S\in\mathcal S_{h}^{\partial},\ S\subset\partial T,
  \end{cases}
\end{equation*}
where the labels $T_{\pm}$ are fixed (but otherwise arbitrary) on each
interior facet. For $v_{h}\in(\mathcal{L}^{k}(\mathcal T_{h}))^{d}$,
$k\in\mathbb{N}_{0}$, and $S\in\mathcal S_{h}$, the \emph{normal jump} is
\begin{equation*}
  \llbracket v_{h}\cdot n\rrbracket_{S}
  \;:=\;\begin{cases}
    v_{h}|_{T_{+}}\cdot n_{T_{+}}+v_{h}|_{T_{-}}\cdot n_{T_{-}}
    & \text{if } S\in\mathcal S_{h}^{i},\ \partial T_{+}\cap\partial T_{-}=S,\\
    v_{h}|_{T}\cdot n_{T}
    & \text{if } S\in\mathcal S_{h}^{\partial},\ S\subset\partial T,
  \end{cases}
\end{equation*}
where $n_{T_-}$ is the outward normal to $T_-$ and $n_{T_+}=-n_{T_-}$. The broken gradient
$\nabla_{h}:\mathcal{L}^{1}(\mathcal T_{h})\to(\mathcal{L}^{0}(\mathcal T_{h}))^{d}$ is defined by
\[(\nabla_{h}v_{h})|_{T}:=\nabla(v_{h}|_{T})\text{ for every }
T\in\mathcal T_{h}.\] 
We collect here the two local $L^2$-projections used throughout, together with
their approximation properties.
We denote by $\Pi_h$ and $\pi_h$ the local
$L^2$-projections onto $\mathcal L^0(\mathcal T_h)$ (elementwise) and
$\mathcal L^0(\mathcal S_h)$ (facetwise), respectively; see, e.g., \cite{EG21I}.
There is a constant $C>0$, depending only on the shape-regularity of $\mathcal{T}_h$, such that
\begin{subequations}\label{eq:proj-approx}
\begin{alignat}{2}
   \|v-\Pi_h v\|_{L^2(T)}
   &\le C\,h_T^{r}\,|v|_{H^{r}(T)},
   &&\qquad v\in H^{r}(T),\ r\in[0,1],\label{eq:proj-approx-T}\\
   \|v-\pi_h v\|_{L^2(S)}
   &\le C\,h_S^{r}\,|v|_{H^{r}(S)},
   &&\qquad v\in H^{r}(S),\ r\in[0,1],\label{eq:proj-approx-S}
\end{alignat}
\end{subequations}
where for $r\in (0,1)$, $|\cdot|_{H^r}$ denotes the Sobolev-Slobodeckij seminorm.

\subsection{The Crouzeix--Raviart finite element space}
 
The Crouzeix--Raviart space~\cite{CR73} is defined as the space of elementwise affine functions whose facet
averages are single-valued across interior facets: 
\begin{align}
  \label{eq:CR-def}
  \mathcal S^{1,\mathrm{cr}}(\mathcal T_{h})
  &:= \cbr[1]{v_{h}\in\mathcal{L}^{1}(\mathcal T_{h})\,:\,
     \pi_{h}\llbracket v_{h}\rrbracket_{S}=0\ \text{for all }
     S\in\mathcal S_{h}^{i}}.
\end{align}
Note that functions in $\mathcal S^{1,\mathrm{cr}}(\mathcal T_{h})$ can equivalently be characterized by continuity at the barycenter $x_S$ of each interior facet $S \in \mathcal{S}_h^i$.
The canonical
basis of the Crouzeix--Raviart space $\mathcal S^{1,\mathrm{cr}}(\mathcal T_{h})$ is furnished by the set of functions $\varphi_S \in \mathcal S^{1,\mathrm{cr}}(\mathcal T_{h})$ satisfying
$\varphi_{S}(x_{S'})=\delta_{S,S'}$ for $S,S'\in\mathcal S_{h}$. We also introduce the following subspace of $\mathcal{S}^{1,\mathrm{cr}}(\mathcal{T}_h)$ with vanishing trace at facet barycenters:
\begin{align*}
  \mathcal S_0^{1,\mathrm{cr}}(\mathcal T_{h})
  &:= \cbr[1]{v_{h}\in \mathcal{S}^{1,\mathrm{cr}}(\mathcal{T}_h)\,:\,
     v_h(x_S) = 0, \text{ for all }
     S\in\mathcal S_{h}^\partial}.
\end{align*}
The Crouzeix--Raviart quasi-interpolant is the linear operator
$\Pi_{h}^{\mathrm{cr}}: H^{1}(\Omega)\to
\mathcal S^{1,\mathrm{cr}}(\mathcal T_{h})$ defined by
 \begin{align} \label{eq:CR-qi}
 \Pi_{h}^{\mathrm{cr}} v
  \;:=\;\sum_{S\in\mathcal S_{h}}\langle v\rangle_{S}\,\varphi_{S}.    
 \end{align} 
We record a number of key properties satisfied by the Crouzeix--Raviart interpolant below.
\begin{lemma}[Crouzeix--Raviart interpolant {\rm \cite{EG21I}}]
\label{lem:CR-qi} 
For every $v \in H^1(\Omega)$,
\begin{subequations}
\label{eq:CR-commutation}
\begin{align}
  \nabla_{h}\Pi_{h}^{\mathrm{cr}}v
  &\;=\;\Pi_{h}\nabla v
  \qquad\text{a.e. in }\Omega,\label{eq:CR-comm-grad}\\
  \pi_{h}\Pi_{h}^{\mathrm{cr}}v
  &\;=\;\pi_{h}v
  \qquad\text{a.e. on }\cup_{S \in \mathcal{S}_h} S.\label{eq:CR-comm-trace}
\end{align}
\end{subequations}
For every $s\in[0,1]$, there exists $c>0$, independent of $h>0$, such
that for every $v\in H^{1+s}(T)$, $T\in\mathcal T_{h}$,
\begin{align}
  \|v-\Pi_{h}^{\mathrm{cr}}v\|_{L^{2}(T)}
  +h_{T}\|\nabla v-\nabla_{h}\Pi_{h}^{\mathrm{cr}}v\|_{L^{2}(T)}
  &\;\le\;c\,h_{T}^{1+s}\,|v|_{H^{1+s}(T)}.
\label{eq:CR-approx-vol}
\end{align}
\end{lemma}
 
\subsection{The Raviart--Thomas finite element space}
For $k\in\mathbb{N}_0$, let $\widetilde{\mathbb{P}}^{k}(T)$ be the space of homogeneous polynomials of degree $k$ on $T$. The Raviart--Thomas spaces of order $k$~\cite{RT77,Nedelec80} are
\begin{align*}
  \mathcal{RT}^{k}(T)&:=\mathbb{P}^{k}(T)^{d}\oplus x\,\widetilde{\mathbb{P}}^{k}(T),\qquad
  \mathcal{RT}^{k}_{0}(T):=\bigl\{y\in\mathcal{RT}^{k}(T):\ y\cdot n_T=0\ \text{on }\partial T\bigr\},\\
  \mathcal{RT}^{k}(\mathcal T_{h})&:=\bigl\{y_{h}\in H(\operatorname{div};\Omega):\ y_{h}|_{T}\in\mathcal{RT}^{k}(T)\ \text{for all }T\in\mathcal T_{h}\bigr\}.
\end{align*}
For $y\in\mathcal{RT}^{k}(T)$, $\operatorname{div}y\in\mathbb{P}^{k}(T)$ and $y\cdot n_T|_S\in\mathbb{P}^{k}(S)$ on each facet $S\subset\partial T$ \cite{EG21I}. Section~\ref{sec:discrete_problem} uses only $k=0$, and the case $k=1$ appears in Section~\ref{sec:numerical_experiments}. In particular, $y_{h}\in\mathcal{RT}^{0}(\mathcal T_{h})$ if and only
if $y_{h}|_{T}(x)=a_{T}+b_{T}x$ with
$a_{T}\in\mathbb{R}^{d}$ and $b_{T}\in\mathbb{R}$ on each
$T\in\mathcal T_{h}$ and  
$\llbracket y_{h}\cdot n\rrbracket_{S} = 0$ across every interior facet
$S\in\mathcal S_{h}^{i}$.
We will also require the following subspace of $\mathcal{RT}^0(\mathcal{T}_h)$ with vanishing flux on the boundary:
\begin{align*}
\mathcal{RT}^0_0(\mathcal{T}_h) &:= \{y_h\in \mathcal{RT}^0(\mathcal{T}_h) \, : \, y_h\cdot  n= 0\text{ a.e.\ on }\partial\Omega\}. 
%\mathcal{R}T^0_C(\mathcal{T}_h)& := \{y_h\in \mathcal{R}T^0(\mathcal{T}_h) \, : \, y_h\cdot \bm n|_{S}= 0, \text{ for all }
     %S\in\mathcal S_{h}^C\}.
\end{align*}
The canonical
basis of the Raviart--Thomas space $\mathcal{RT}^{0}(\mathcal T_{h})$ is furnished by the set of vector fields $\bm \psi_S \in  \mathcal{RT}^0(\mathcal{T}_h)$, $S \in  \mathcal{S}_h$, satisfying  $ \psi_S|_{S'}\cdot  n_{S'} = \delta_{S,S'}$ on $S'$ for all ${S' \in  \mathcal{S}_h}$,  where~$ n_S$ is the unit normal vector on $S$ pointing from $T_-$ to $T_+$~if~${T_+,T_- \in  \mathcal{T}_h}$~with~${S = \partial T_+\cap \partial T_-}$. For $s > \frac{1}{2}$, the Raviart--Thomas quasi-interpolant is the linear operator
$\Pi_{h}^{\mathrm{rt}}:(H^{s}(\Omega))^{d}\cap H(\textup{div};\Omega)\to
\mathcal{RT}^{0}(\mathcal T_{h})$~defined~by
	\begin{align}
		\Pi_h^{\mathrm{rt}} y := \sum_{S\in \mathcal{S}_h}{\langle y\cdot n_S\rangle_S\,\psi_S}.\label{RT-interpolant}
	\end{align}
We collect a number of key properties satisfied by the Raviart--Thomas interpolant.
\begin{lemma}[Raviart--Thomas quasi-interpolant {\rm \cite{EG21I}}]
\label{lem:RT-qi} 
For every
$y\in(H^{s}(\Omega))^{d}\cap H(\operatorname{div};\Omega)$ with $s\in(\frac12,1]$, we have
\begin{equation}
  \operatorname{div}(\Pi_{h}^{\mathrm{rt}}y)
  \;=\;\Pi_{h}(\operatorname{div}\,y)
  \qquad\text{a.e. in }\Omega.\label{eq:RT-comm-div}
\end{equation}
Moreover, there exists $C>0$, independent of $h>0$, such that for every $T\in\mathcal T_{h}$, the following approximation property holds:
\begin{equation}
  \label{eq:RT-approx}
  \|y-\Pi_{h}^{\mathrm{rt}}y\|_{L^{2}(T)}
  \;\le\;C\,h_{T}^{s}\,|y|_{H^{s}(T)}.
\end{equation}
\end{lemma}

\subsection{The discrete integration-by-parts formula}

The discrete duality framework used in
Section~\ref{sec:discrete_problem} relies on the following
orthogonality/integration-by-parts identity relating
$\mathcal{RT}^{0}(\mathcal T_{h})$ and
$\mathcal S^{1,\mathrm{cr}}(\mathcal T_{h})$.
 
\begin{lemma}[Discrete integration by parts]\cite[§2.4, eq.~(4)]{BartelsWang21}
\label{lem:discrete-IBP}
For every $v_{h}\in\mathcal S^{1,\mathrm{cr}}(\mathcal T_{h})$ and
every $y_{h}\in\mathcal{RT}^{0}(\mathcal T_{h})$,
\begin{equation}
  \label{eq:discrete-IBP}
  (\nabla_{h}v_{h},\Pi_{h}y_{h})_{\Omega}
    +(\Pi_{h}v_{h},\operatorname{div}y_{h})_{\Omega}
  \;=\;(\pi_{h}v_{h},y_{h}\cdot n)_{\partial\Omega}.
\end{equation}
\end{lemma}
Next, we present a lifting lemma whose proof follows that of \cite[Lem.~A.1]{BartelsGudiKaltenbach25}.
\begin{lemma}[Discrete lifting]\label{lem:disc-lifting}
Let $\overline{z}_h \in (\mathcal{L}^0(\mathcal{T}_h))^d$ and
$g_h \in \mathcal{L}^0(\mathcal{T}_h)$ satisfy the compatibility
condition
\begin{equation}\label{eq:compat-lift}
   (\overline{z}_h,\nabla_h r_h)_\Omega + (g_h,\Pi_h r_h)_\Omega \;=\; 0
   \qquad\forall\,r_h\in\mathcal{S}^{1,\mathrm{cr}}_{0}(\mathcal{T}_h).
\end{equation}
Then there
exists $z_h\in\mathcal{RT}^0(\mathcal{T}_h)$ with
$$\Pi_hz_h=\overline{z}_h\quad\text{a.e.\ in }\Omega,
\qquad
\operatorname{div}z_h=g_h\quad\text{a.e.\ in }\Omega.$$
\end{lemma}

\section{The double obstacle problem}\label{sec:double_obstacle}
 
Throughout this section the data satisfy
\begin{equation}\label{eq:standing_data}
  f\in L^2(\Omega),\qquad u_D\in H^{\frac12}(\partial\Omega),\qquad \chi,\xi\in H^{1}(\Omega),
\end{equation}
together with the compatibility conditions
\begin{equation}\label{eq:compatibility}
  \chi\le\xi \ \text{ a.e. in }\Omega,\qquad \chi\le u_D\le\xi \ \text{ a.e. on }\partial\Omega .
\end{equation}
The problem is the minimization of $I : H^{1}(\Omega) \to \mathbb{R} \cup \{+\infty\}$,
\begin{equation}\label{Primal_problem}
I(v) = \frac{1}{2} \|\nabla v\|^2_{L^2(\Omega)} - (f, v)_{\Omega} + I_{+}^\Omega(v-\chi)+ I_{+}^\Omega(\xi-v)+I_{\{u_D\}}^{\partial\Omega}(v),
\end{equation}
where:
\begin{align*}
    I_{+}^{\Omega}(v) &= \begin{cases}
  0, & v \geq 0\ \text{ a.e. in } \Omega, \\
  +\infty, & \text{else}, 
    \end{cases} 
    &
    I_{\{u_D\}}^{\partial\Omega}(v) &= \begin{cases}
  0, & v =u_D \ \text{ a.e. on } \partial\Omega, \\
  +\infty, & \text{else}. 
  \end{cases}
    \end{align*}
Note that $I_{+}^\Omega(v-\chi)+ I_{+}^\Omega(\xi-v)+I_{\{u_D\}}^{\partial\Omega}(v)$ can be written as $I_K(v)$, where
\[
  K := \left\{ v \in H^{1}(\Omega) :  \chi\leq v\leq \xi \ \text{a.e. in } \Omega, \ v = u_D \ \text{on } \partial\Omega \right\}
\]
and $I_K$ is the indicator functional of the convex set $K$. Under \eqref{eq:compatibility} the set $K$ is non-empty (any $H^{1}(\Omega)$-lifting $\tilde{u}_D$ of $u_D$ truncated as $\max\{\chi,\min\{\xi,\tilde{u}_D\}\}$ belongs to $K$), closed and convex. The well-posedness of this problem is given by Stampacchia's theorem for symmetric coercive bilinear forms \cite[Thm.~5.6]{Brezis11}.
 
\begin{theorem}[Existence and uniqueness of the primal solution]\label{thm:primal_existence}
Under \eqref{eq:standing_data}--\eqref{eq:compatibility}, the functional $I$ in \eqref{Primal_problem} admits a unique minimizer $u\in K$. Moreover, $u\in K$ is the primal solution if and only if
  \begin{equation}\label{eq:var_inequality}
      (\nabla u,\nabla(v-u))_\Omega\geq (f,v-u)_\Omega\quad\forall\,v\in K.
  \end{equation}
\end{theorem}

\subsection{The dual problem}\label{subsec:cts_dual}
We first present a dual formulation that does not require additional regularity assumptions, and then we show how we can represent this dual problem in the classical divergence form under the assumption that $\Delta u\in L^2(\Omega) $.

\subsubsection{Dual formulation under no extra regularity assumption}
Let $\tilde{D}:(L^2(\Omega))^d\to \mathbb{R}\cup\{-\infty\}$ be the Fenchel dual functional of $I$ given by:
\begin{equation}\label{eq:cts_dual_no_regularity}
    \tilde{D}(y)=-\frac{1}{2}\|y\|^2_{L^2(\Omega)}-\Phi(y),
\end{equation}
where $\Phi(y)=\sup_{v\in K}\{(f,v)_{\Omega}-(y,\nabla v)_{\Omega}\}$.
\begin{theorem}[Regularity free dual]\label{thm:cts_duality_free_regularity}
    The problem
    \begin{equation} \label{eq:cts_predual_no_regularity_no_regularity}
        \tilde{D}(z) = \sup_{y \in (L^2(\Omega))^d} \tilde{D}(y)
    \end{equation}
is the Fenchel dual of \eqref{Primal_problem}. It admits a unique solution $z\in (L^2(\Omega))^d$, strong duality
\begin{equation}\label{eq:cts_strong_duality_no_regularity}
   I(u)=\tilde{D}(z)
\end{equation}
holds, and the primal-dual pair $(u,z)$ satisfies
    \begin{align}
        z&= \nabla u \quad \text{a.e. in }\Omega.\label{eq:cts_optimality_1_no-regularity}
    \end{align}
    All statements hold without any regularity assumption on $u$.
\end{theorem}
\begin{proof}
    Define $F(v)=- ( f ,v) + I_{K}(v)$, $\Lambda v=\nabla v$ and $G(y)=\frac{1}{2} \|y\|^2_{L^2(\Omega)}$ so that 
    \[
    I(v)=G( \Lambda v)+F(v)
    \]
    and $G^*=G$. Assume that $y\in (L^2(\Omega))^d$. Then,
    \[
    F^*(-\Lambda^*y)=\sup_{v\in K}\{-(y,\nabla v)+(f,v)\}=\Phi(y),
    \]
    so 
    \[
    \tilde{D}(y)=-G^*(y)-F^*(-\Lambda^*y)=-\frac{1}{2}\|y\|^2_{L^2(\Omega)}-\Phi(y).
    \] 
    Weak duality then follows: 
    \[
    \inf_{v\in K}I(v)\geq \sup_{y\in (L^2(\Omega))^d}\tilde{D}(y).\] 
    To achieve strong duality, we invoke the Fenchel–Rockafellar theorem~\cite[Rem.~4.2, pp.~60--61]{ET99}. The conditions of the theorem are met, since $G=\frac12\|\cdot\|^2$ is finite and continuous everywhere in $(L^2(\Omega))^d$, while $F$ is finite at some point since $K\not=\emptyset$. Hence strong duality holds: 
    \[\inf_{v\in K}I(v)= \sup_{y\in (L^2(\Omega))^d}\tilde{D}(y),\] 
    and the supremum is attained at some $z\in (L^2(\Omega))^d$. The strict convexity of $G^*=G=\frac12\|\cdot\|^2$ makes the maximizer $z\in (L^2(\Omega))^d$ unique. Furthermore, by strong duality, we have that
    \[\underbrace{F(u)+F^*(-\Lambda^*z)+( z,\Lambda u)_\Omega}_{\geq 0}+\underbrace{G(\Lambda u)+G^*(z)-( z,\Lambda u)_\Omega}_{\geq 0}=0,\]
    and consequently
    \[G^*(z)-( z,\Lambda u)_\Omega +G(\Lambda u)=0,\]
    that is, $\frac12\|\nabla u-z\|^2_{L^2(\Omega)}=0$, so $z=\nabla u$ a.e. in $\Omega$. By \eqref{eq:var_inequality},
    \[-(\nabla u,\nabla u)_\Omega+(f,u)_\Omega\geq -(\nabla u,\nabla v)_\Omega+(f,v)_\Omega\quad\forall\,v\in K.\]
    Hence $\Phi(\nabla u)$ is attained at $v=u$ and $\Phi(\nabla u)=(f,u)_\Omega-\|\nabla u\|^2_{L^2(\Omega)}$.
\end{proof}

\subsubsection{Dual formulation under $\Delta u\in L^2(\Omega)$}\label{subsection_dual_regular}

The regularity-free dual is not directly computable, since for a general $y\in (L^2(\Omega))^d$, $\Phi$ is a constrained supremum over $K$ for which no pointwise formula is available. We first show that such a formula exists if we restrict $\Phi$ to $H(\operatorname{div};\Omega)$, without any assumption on $u$. Take $F,\Lambda$ and $G$ as in the proof of Theorem~\ref{thm:cts_duality_free_regularity}. For $y\in H(\operatorname{div};\Omega)$, integration by parts gives
\begin{align*}
    F^*(-\Lambda^*y)&=\sup_{v\in H^1(\Omega)}\{(-\Lambda^*y,v)-F(v)\}\\
    &=\sup_{v\in H^1(\Omega)}\left\{-( y,\nabla v)_{\Omega}+ ( f ,v)_{\Omega} - I_{+}^\Omega(v-\chi)- I_{+}^\Omega(\xi-v)-I_{\{u_D\}}^{\partial\Omega}(v)\right\}\\
    &=\sup_{v\in H^1(\Omega)}\Big\{( \operatorname{div}y,v)_{\Omega}-\langle v,y\cdot n\rangle_{\partial\Omega}+ ( f ,v)_{\Omega} - I_{+}^\Omega(v-\chi)- I_{+}^\Omega(\xi-v)
    -I_{\{u_D\}}^{\partial\Omega}(v)\Big\} \\
    &= \sup_{\substack{v\in H^1(\Omega)\\ v=u_D \text{ on } \partial\Omega}}\left\{ (\operatorname{div}y+f, v)_{\Omega}- I_{+}^\Omega(v-\chi)- I_{+}^\Omega(\xi-v)\right\}-\langle u_D,y\cdot n\rangle_{\partial\Omega},
\end{align*}
with the last equality resulting from the application of the constraint $v = u_D$ on $\partial \Omega$. Thus,
\begin{equation} \label{eq:Phi_with_y_in_Hdiv}
    F^*(-\Lambda^*y) = \sup_{v\in K} \ (\operatorname{div}y+f, v)_{\Omega}-\langle u_D,y\cdot n\rangle_{\partial\Omega}.
\end{equation}
The supremum in this expression can be computed explicitly using the obstacles $\chi$ and $\xi$, as shown below.

\begin{lemma} 
    Let
    \begin{equation}\label{eq:eta_def}
    \eta(\operatorname{div}y) := \begin{cases}
                \xi(x), & \text{if } \operatorname{div}y(x)+f(x)\geq 0 , \\
                \chi(x), & \text{otherwise}
            \end{cases}
    \qquad \text{a.e. in }\Omega.
    \end{equation}
    Then, for any $y\in H(\operatorname{div};\Omega)$, there holds
    \begin{equation} \label{eq:sup_with_eta}
        F^*(-\Lambda^*y)= (\operatorname{div}y+f,\eta(\operatorname{div}y))_{\Omega}-\langle u_D,y\cdot n\rangle_{\partial\Omega}.
    \end{equation}    
\end{lemma}

\begin{proof}
    Set $g:=\operatorname{div}y+f\in L^2(\Omega)$ and $K_{L^2}:=\{w\in L^2(\Omega):\chi\leq w\leq\xi \text{ a.e. in }\Omega\}$. Since $v \mapsto (g,v)_\Omega$ is continuous in $L^2(\Omega)$ and $K$ is dense in $K_{L^2}$ with respect to the $L^2(\Omega)$-norm (Lemma~\ref{lem:density_k_into_K_L^2}), the supremum over $K$ in \eqref{eq:Phi_with_y_in_Hdiv} equals the supremum over $K_{L^2}$ and therefore
    \begin{align*}
        F^*(-\Lambda^*y)&=\sup_{v\in K_{L^2}}(\operatorname{div}y+f, v)_{\Omega}-\langle u_D,y\cdot n\rangle_{\partial\Omega}.
    \end{align*}
    For every $w\in K_{L^2}$ we have $gw\leq g\eta(\operatorname{div}y)$ a.e. in $\Omega$, because $\eta(\operatorname{div}y)=\xi\geq w$ where $g\geq 0$ and $\eta(\operatorname{div}y)=\chi\leq w$ where $g<0$; moreover, $\eta(\operatorname{div}y)\in K_{L^2}$. Therefore, the supremum over $K_{L^2}$ is attained pointwise: 
    \[
    \sup_{v\in K}(g, v)_{\Omega}=(g, \eta(\operatorname{div}y))_{\Omega},
    \]
    and \eqref{eq:sup_with_eta} holds.
\end{proof}

Consequently, $\tilde{D}(y)=-G^*(y)-F^*(-\Lambda^*y)$ has the explicit form
\begin{equation}\label{eq:D}
    \tilde{D}(y)=D(y)\quad \text{for all } y\in H(\operatorname{div};\Omega),
\end{equation}
where
\begin{equation}\label{eq:cts_dual}
    D(y) := -\frac{1}{2}\|y\|^2_{L^2(\Omega)}-(\operatorname{div}y+f,\eta(\operatorname{div}y))_{\Omega}+\langle u_D, y\cdot n\rangle_{\partial\Omega}.
\end{equation}
If, in addition, $\Delta u\in L^2(\Omega)$, then the maximizer $\nabla u$ of $\tilde{D}$ from Theorem~\ref{thm:cts_duality_free_regularity} satisfies $\operatorname{div}\nabla u=\Delta u\in L^2(\Omega)$, that is, $\nabla u\in H(\operatorname{div};\Omega)$. Hence
$$\sup_{y\in H(\operatorname{div};\Omega)}\tilde{D}(y)=\sup_{y\in (L^2(\Omega))^d}\tilde{D}(y),$$
and by \eqref{eq:D} the dual problem can be posed on $H(\operatorname{div};\Omega)$ with the explicit functional $D$.

\begin{theorem}[Fenchel dual, strong duality and optimality conditions]\label{thm:cts_duality} Assume the solution of the primal problem \eqref{Primal_problem} satisfies $\Delta u\in L^2(\Omega)$. Then, the problem
    \begin{equation} \label{eq:cts_predual}
        D(z) = \sup_{y \in H(\operatorname{div};\Omega)} D(y)
    \end{equation}
admits a unique solution $z\in H(\operatorname{div};\Omega)$. Furthermore, there holds

\begin{enumerate}[label=(\roman*)]
    \item Strong duality:
\begin{equation}\label{eq:cts_strong_duality}
   I(u)=D(z).
\end{equation}
\item The primal-dual pair $(u,z)$ satisfies the optimality conditions
    \begin{subequations} \label{eq:cts_optimality}
    \begin{align}
        z&= \nabla u, \label{eq:cts_optimality_1}\\
        0&=   (\operatorname{div}z+f,\eta(\operatorname{div}z)-u). \label{eq:cts_optimality_2}
    \end{align}
    \end{subequations}
\end{enumerate}
\end{theorem}
\begin{proof}
Since $\nabla u$ maximizes $\tilde{D}$ over $(L^2(\Omega))^d$ and $\nabla u\in H(\operatorname{div};\Omega)$, it follows from \eqref{eq:D} that $z:=\nabla u$ maximizes $D$ over $ H(\operatorname{div};\Omega)$, which proves the existence of a solution and \eqref{eq:cts_optimality_1}, and that $D(z)=\tilde{D}(\nabla u)$ by Theorem~\ref{thm:cts_duality_free_regularity}, which is \eqref{eq:cts_strong_duality}. If $y^*\in H(\operatorname{div};\Omega)$ is another maximizer, then $\tilde{D}(y^*)=D(y^*)=I(u)$. So $y^*=\nabla u$ by the uniqueness in Theorem~\ref{thm:cts_duality_free_regularity}; therefore, $z$ is unique.

It remains to prove \eqref{eq:cts_optimality_2}. As in the proof of Theorem~\ref{thm:cts_duality_free_regularity}, strong duality \eqref{eq:cts_strong_duality} and the Fenchel-Young inequality give
\[F(u)+( z,\Lambda u)_\Omega +F^*(-\Lambda^* z)=0,\]
where $z$ and $u$ are the solutions of the dual and primal problems, respectively. This gives 
\begin{align*}
    0&= (\operatorname{div}z+f,\eta(\operatorname{div}z) )_{\Omega}-\langle u_D,z\cdot n\rangle_{\partial\Omega}+( z,\nabla u)_{\Omega}- ( f, u)_{\Omega} \\&+ I_{+}^\Omega(u-\chi)+ I_{+}^\Omega(\xi-u)+I_{\{u_D\}}^{\partial\Omega}(u).
\end{align*}
Since $u\in K$, this reduces to
\begin{align*}
    0&= (\operatorname{div}z+f,\eta(\operatorname{div}z))_{\Omega}-\langle u_D,z\cdot n\rangle_{\partial\Omega}+( z,\nabla u)_{\Omega}- ( f ,u)_{\Omega}\\&= (\operatorname{div}z+f,\eta(\operatorname{div}z))_{\Omega}- ( f+\operatorname{div}z,u)_{\Omega}\\&= ( \operatorname{div}z+f,\eta(\operatorname{div}z)-u)_{\Omega},
\end{align*}
where in the second step we used integration by parts and $u=u_D$ on $\partial\Omega$.
\end{proof}

\begin{remark}
    By \eqref{eq:D}, $D(y)=\tilde{D}(y)$ for every $y\in H(\operatorname{div};\Omega)$ without any assumption of regularity in $u$. In particular, weak duality
    \begin{equation}\label{eq:weak_duality}
        D(y)\leq \sup_{(L^2(\Omega))^d}\tilde{D}=I(u)\quad\text{for all } y\in H(\operatorname{div};\Omega)
    \end{equation}
    holds unconditionally. The assumption $\Delta u\in L^2(\Omega)$ is needed only for the existence of a maximizer of $D$ in $H(\operatorname{div};\Omega)$, i.e. for \eqref{eq:cts_strong_duality} and \eqref{eq:cts_optimality}.
\end{remark}

The integrand in \eqref{eq:cts_optimality_2} has a definite sign, which provides the following complementarity result.
 
\begin{corollary}[Complementarity]\label{cor:cts_complementarity}
Let $(u,z)$ be the primal-dual pair of Theorem~\ref{thm:cts_duality}. Then, for a.e.\ $x\in\Omega$, either $\operatorname{div}z+f=0$ or $\eta(\operatorname{div}z)=u$. More precisely,
\[
   \operatorname{div}z+f>0 \ \Rightarrow\ u=\xi,\qquad
   \operatorname{div}z+f<0 \ \Rightarrow\ u=\chi,\qquad
   \chi<u<\xi \ \Rightarrow\ \operatorname{div}z=-f .
\]
\end{corollary}
\begin{proof}
Set $\Omega_1=\{x\in\Omega:\operatorname{div}z+f>0\}$ and $\Omega_2=\{x\in\Omega:\operatorname{div}z+f<0\}$. On $\Omega_1$ we have $\eta(\operatorname{div}z)=\xi\ge u$, and on $\Omega_2$ we have $\eta(\operatorname{div}z)=\chi\le u$; hence the integrand of \eqref{eq:cts_optimality_2} satisfies
\begin{equation*}
   \bigl(\operatorname{div}z+f\bigr)\bigl(\eta(\operatorname{div}z)-u\bigr)
   =\begin{cases}
       (\operatorname{div}z+f)(\xi-u)\ge0 & \text{a.e.\ in }\Omega_1,\\[0.2em]
       (\operatorname{div}z+f)(\chi-u)\ge0 & \text{a.e.\ in }\Omega_2,
    \end{cases}
\end{equation*}
and vanishes a.e.\ on $\Omega\setminus(\Omega_1\cup\Omega_2)$. Since this nonnegative integrand has zero integral by \eqref{eq:cts_optimality_2}, it vanishes a.e.; thus $(\operatorname{div}z+f)(\xi-u)=0$ a.e.\ in $\Omega_1$ and $(\operatorname{div}z+f)(\chi-u)=0$ a.e.\ in $\Omega_2$. The three implications follow at once: where $\operatorname{div}z+f>0$ the factor $\xi-u$ must vanish, so $u=\xi$; where $\operatorname{div}z+f<0$ the factor $\chi-u$ must vanish, so $u=\chi$; and where $\chi<u<\xi$ neither endpoint is attained, forcing $\operatorname{div}z+f=0$.
\end{proof}

The assumption $\Delta u \in L^2(\Omega)$ in Theorem \ref{thm:cts_duality} is not restrictive, as it follows from mild conditions on the data, which we now discuss.
With $\lambda:=\Delta u+f$, 
Corollary~\ref{cor:cts_complementarity} gives $\lambda\leq 0$ on $\{u=\chi\}$, $\lambda\geq 0$ on $\{u=\xi\}$, 
and $\lambda=0$ on $\{\chi < u < \xi\}$. On $\{u=\chi=\xi\}$, no sign restriction is imposed on $\lambda$.
Formally, $\lambda=f+\Delta \chi$ on the lower contact set and $\lambda=f+\Delta \xi$ on the upper contact set. The rigorous statement is the bilateral Lewy-Stampacchia inequality for $u_D=0$ on $\partial\Omega$. The nonzero case follows using a weak harmonic extension of $u_D$.
\begin{theorem}[{Bilateral Lewy--Stampacchia inequality \cite{MokraneMurat04}; see also \cite[Theorem~1.3]{MoMu05}}]\label{thm:lewy-stampachhia}
Let \eqref{eq:standing_data} and \eqref{eq:compatibility} hold, let $u_D=0$ on $\partial\Omega$, and assume that $f+\Delta\chi$ and $f+\Delta\xi$ are Radon measures on $\Omega$ whose positive and negative parts belong to $H^{-1}(\Omega)$. Then the minimizer $u$ of \eqref{Primal_problem} satisfies
\begin{equation}\label{eq:lewy_stampacchia}
  -(f+\Delta\chi)^-\le f+\Delta u\le (f+\Delta\xi)^+\quad\text{in the sense of measures.}
\end{equation}
In particular, if $(f+\Delta\chi)^-,(f+\Delta\xi)^+\in L^p(\Omega)$ for some $p\in[2,\infty]$, then $\lambda=f+\Delta u\in L^p(\Omega)$ and \eqref{eq:lewy_stampacchia} holds a.e.\ in $\Omega$; if moreover $f\in L^p(\Omega)$, then $\Delta u\in L^p(\Omega)$. These hypotheses are met when $f,\Delta\chi,\Delta\xi\in L^p(\Omega)$.
\end{theorem}

\subsection{A posteriori analysis}\label{sec:posteriori_analysis}
Let us introduce the \emph{primal-dual gap estimator} $\eta_{\rm gap}^2: K \times H(\operatorname{div};\Omega) \to [0,+\infty)$, 
\[
\eta_{\rm gap}^2(v,y) := I(v) - D(y).
\]
It involves only the data and the pair $(v,y)$, where $v$ and $y$ can be any admissible approximations, e.g., conforming reconstructions of discrete solutions, so it is computable. Furthermore, by strong duality \eqref{eq:cts_strong_duality}, the gap closes at the exact solution pair, i.e., $\eta_{\rm gap}^2(u,z) = 0$. The following lemma characterizes this quantity, making $\eta_{\rm gap}^2$ a natural candidate for an a posteriori error estimator (see Section~\ref{sec:numerical_experiments}).

\begin{lemma}\label{lem:continuous_gap}
For every $v \in K$ and $y\in H(\operatorname{div};\Omega)$, the following decomposition holds:
\begin{align} \label{eq:def_eta_gap_continuous}
    \eta_{\rm gap}^2(v,y) &=\frac{1}{2} \|\nabla v-y\|^2_{L^2(\Omega)} +( \operatorname{div}y+f,\eta(\operatorname{div}y)-v)_{\Omega}
\end{align}
and both terms are non-negative.
\end{lemma}
\begin{proof}
Let $v\in K$, $y\in H(\operatorname{div};\Omega)$. Then,
\begin{align*}
    \eta^2_{\rm gap}(v,y)&=\frac{1}{2} \|\nabla v\|^2_{L^2(\Omega)} - ( f ,v)_{\Omega} + I_{+}^\Omega(v-\chi)+ I_{+}^\Omega(\xi-v)+I_{\{u_D\}}^{\partial\Omega}(v)+\frac{1}{2}\|y\|^2_{L^2(\Omega)}\\&+(\operatorname{div}y+f,\eta(\operatorname{div}y)\,)_{\Omega}-\langle u_D,y\cdot n\rangle_{\partial\Omega},
\end{align*}
and since $v\in K$, this becomes
\begin{align*}
    \eta^2_{\rm gap}(v,y)&=\frac{1}{2} \|\nabla v\|^2_{L^2(\Omega)} - (f ,v)_{\Omega} +\frac{1}{2}\|y\|^2_{L^2(\Omega)}+(\operatorname{div}y+f,\eta(\operatorname{div}y)\,)_{\Omega}-\langle u_D,y\cdot n\rangle_{\partial\Omega}\\&=\frac{1}{2} \|\nabla v-y\|^2_{L^2(\Omega)} - ( f ,v)_{\Omega} +(y,\nabla v)_{\Omega}+ (\operatorname{div}y+f,\eta(\operatorname{div}y)\,)_{\Omega}-\langle u_D,y\cdot n\rangle_{\partial\Omega}\\&=\frac{1}{2} \|\nabla v-y\|^2_{L^2(\Omega)} - (f ,v)_{\Omega}-( \operatorname{div}y,v)_{\Omega}+ (\operatorname{div}y+f,\eta(\operatorname{div}y)\,)_{\Omega}\\&=\frac{1}{2} \|\nabla v-y\|^2_{L^2(\Omega)} + (\operatorname{div}y+f,\eta(\operatorname{div}y)-v)_{\Omega},
\end{align*}
as desired. In the last term, $\eta(\operatorname{div}y)=\xi\geq v$ where $\operatorname{div}y+f\geq 0$, and $\eta(\operatorname{div}y)=\chi\leq v$ where $\operatorname{div}y+f<0$; therefore, the integrand is nonnegative.
\end{proof}
From now on until the end of this subsection, except in Corollary~\ref{cor:upper_bound_no_regularity}, we assume $\Delta u\in L^2(\Omega)$. We define $\rho_I^2:K\to\mathbb{R}$ and $\rho_{-D}^2:H(\operatorname{div};\Omega)\to\mathbb{R}$ as $\rho_I^2(v)=I(v)-I(u)\geq 0$ and $\rho_{-D}^2(y)=D(z)-D(y)$, where $u$ and $z$ are the solutions of the primal and dual problems.
\begin{lemma}[Optimal strong convexity measures]\label{lem:convexity_measures}
    For every $v \in K$ and $y \in H(\operatorname{div};\Omega)$, we have that 
    \begin{align}
    \rho_I^2(v) &= \frac{1}{2} \|\nabla (v-u)\|^2_{L^2(\Omega)} +  (\operatorname{div}z+f,u-v)_{\Omega}, \\
    \rho_{-D}^2(y) &= \frac{1}{2}\|y-z\|^2_{L^2(\Omega)}+ (\operatorname{div}y+f,\eta(\operatorname{div}y)-u)_{\Omega},
    \end{align}
    and both remainder terms are non-negative.
\end{lemma}
\begin{proof} First, we have:
    \begin{align*}
        \rho_I^2(v) &= I(v) - I(u)
        \\&=\frac{1}{2} \|\nabla v\|^2_{L^2(\Omega)} - (f ,v)_{\Omega}-\frac{1}{2} \|\nabla u\|^2_{L^2(\Omega)} + ( f ,u)_{\Omega}
        \\&=\frac{1}{2} \|\nabla (v-u)\|^2_{L^2(\Omega)}+( \nabla v,\nabla u)_{\Omega} - ( f, v)_{\Omega}- \|\nabla u\|^2_{L^2(\Omega)} + ( f ,u)_{\Omega}
        \\&=\frac{1}{2} \|\nabla (v-u)\|^2_{L^2(\Omega)}+(\nabla (v-u),\nabla u )_{\Omega}- ( f ,v-u)_{\Omega}.
    \end{align*}%
    By the convex optimality condition \eqref{eq:cts_optimality_1} we obtain that
    \begin{align*}
        \rho_I^2(v) &=\frac{1}{2} \|\nabla (v-u)\|^2_{L^2(\Omega)}+( \nabla (v-u),z)_{\Omega} - ( f ,v-u)_{\Omega}
        \\&=\frac{1}{2} \|\nabla (v-u)\|^2_{L^2(\Omega)}-(v-u,\operatorname{div}z)_{\Omega} - ( f ,v-u)_{\Omega}
        \\&=\frac{1}{2} \|\nabla (v-u)\|^2_{L^2(\Omega)} +  (\operatorname{div}z+f,u-v)_{\Omega}.
    \end{align*}%
    Next,
    \begin{align*}
        \rho_{-D}^2(y) &= -D(y) + D(z)
        \\&= \frac{1}{2}\|y\|^2_{L^2(\Omega)}+ (\operatorname{div}y+f,\eta(\operatorname{div}y) \,)_{\Omega}-\langle u_D,y\cdot n\rangle_{\partial\Omega}-\frac{1}{2}\|z\|^2_{L^2(\Omega)}\\&-(\operatorname{div}z+f,\eta (\operatorname{div}z) \,)_{\Omega}+\langle u_D,z\cdot n\rangle_{\partial\Omega}.
    \end{align*}
    Reordering the terms, we get
     \begin{align*}
        \rho_{-D}^2(y) &=  \frac{1}{2}\|z-y\|^2_{L^2(\Omega)}+(z,y)_{\Omega}+ (\operatorname{div}y+f,\eta(\operatorname{div}y) \,)_{\Omega}-\|z\|^2_{L^2(\Omega)}\\&\quad-(\operatorname{div}z+f,\eta (\operatorname{div}z) \,)_{\Omega}+\langle u_D,(z-y)\cdot n\rangle_{\partial\Omega}\\&=\frac{1}{2}\|z-y\|^2_{L^2(\Omega)}-( \nabla u,z-y)_{\Omega}+ (\operatorname{div}y+f,\eta(\operatorname{div}y) \,)_{\Omega}\\&\quad- (\operatorname{div}z+f,\eta (\operatorname{div}z)\,)_{\Omega}+\langle u_D,(z-y)\cdot n\rangle_{\partial\Omega},
    \end{align*}
    where we have used \eqref{eq:cts_optimality_1}. Integrating by parts, we get the following:
     \begin{align*}
        \rho_{-D}^2(y) &=  \frac{1}{2}\|z-y\|^2_{L^2(\Omega)}+( u,\operatorname{div}z-\operatorname{div}y)_{\Omega}+(\operatorname{div}y+f,\eta(\operatorname{div}y) \,)_{\Omega}\\&\quad- (\operatorname{div}z+f,\eta (\operatorname{div}z) \,)_{\Omega}\\&=\frac{1}{2}\|z-y\|^2_{L^2(\Omega)}+( u,\operatorname{div}z-\operatorname{div}y)_{\Omega}+(\operatorname{div}y+f,\eta(\operatorname{div}y) \,)_{\Omega}\\&\quad- (\operatorname{div}z+f,u)_{\Omega},
    \end{align*}
    where in the last step we have used the optimality condition \eqref{eq:cts_optimality_2}. Consequently, we have
     \begin{align*}
        \rho_{-D}^2(y) &=\frac{1}{2}\|z-y\|^2_{L^2(\Omega)}- (\operatorname{div}y+f,u)_{\Omega}+(\operatorname{div}y+f,\eta(\operatorname{div}y) \,)_{\Omega}\\&=\frac{1}{2}\|y-z\|^2_{L^2(\Omega)}+(\operatorname{div}y+f,\eta(\operatorname{div}y)-u)_{\Omega}.
    \end{align*}
It remains to check the sign of the remainders. With $\lambda=\operatorname{div}z+f$, Corollary~\ref{cor:cts_complementarity} gives $u-v=\xi-v\geq 0$ a.e. on $\{\lambda >0\}$, and $u-v=\chi-v\leq 0$ a.e. on $\{\lambda <0\}$, hence $(\operatorname{div}z+f,u-v)_{\Omega}\geq 0$. The second remainder is nonnegative by the same argument as at the end of the proof of Lemma~\ref{lem:continuous_gap}, applied with $v=u\in K$.
\end{proof}
Since $I(u)=D(z)$ by strong duality \eqref{eq:cts_strong_duality}, the sum of the primal and the dual errors no longer involves the unknown solution.
\begin{theorem}\label{thm:primal-dual-error-identity}
Define $\rho_{\rm tot}^2(v,y) =  \rho_{I}^2(v) + \rho_{-D}^2(y)$. For every $v\in K$ and $y\in H(\operatorname{div};\Omega)$,
    \begin{equation*}
        \rho_{\rm tot}^2(v, y) = \eta_{\rm gap}^2(v,y).
    \end{equation*}
\end{theorem}
\begin{proof}
It follows that
    \begin{align*}
        \rho_{\rm tot}^2(v,y) &= \rho_{I}^2(v) + \rho_{-D}^2(y)\\
        &= I(v) - I(u) + D(z) - D(y) \\
        &= I(v) - D(y) \\
        &= \eta_{\rm gap}^2(v,y) ,
    \end{align*}
which completes the proof.    
\end{proof}
Since both remainders in Lemma~\ref{lem:convexity_measures} are nonnegative, Theorem~\ref{thm:primal-dual-error-identity} implies, for every $v\in K$ and $y\in H(\operatorname{div};\Omega)$,
\begin{equation}\frac12\|\nabla(v-u)\|^2_{L^2(\Omega)}+\frac12\|y-z\|_{L^2(\Omega)}^2\leq \eta_{\rm gap}^2(v,y).
\end{equation}
The first term in this expression survives without any regularity assumption.
\begin{corollary}[Guaranteed upper bound without regularity]\label{cor:upper_bound_no_regularity}
    Under no assumption on $\Delta u$, for every $v\in K$ and $y\in H(\operatorname{div};\Omega)$,
    \[\frac12\|\nabla(v-u)\|^2_{L^2(\Omega)}\leq I(v)-I(u)\leq \eta_{\rm gap}^2(v,y).\]
\end{corollary}
\begin{proof}
By \eqref{eq:var_inequality},
\[I(v)-I(u)=\frac12\|\nabla(v-u)\|^2_{L^2(\Omega)}+(\nabla u,\nabla (v-u) )_{\Omega}- ( f ,v-u)_{\Omega}\geq \frac12\|\nabla(v-u)\|^2_{L^2(\Omega)}.\]
By weak duality \eqref{eq:weak_duality}, $I(u)\geq D(y)$, and therefore 
\[I(v)-I(u)\leq I(v)-D(y)=\eta_{\rm gap}^2(v,y).\]
The proof is complete.
\end{proof}
Corollary~\ref{cor:upper_bound_no_regularity} is relevant for problems in which $\Delta u\not\in L^2(\Omega)$, because the dual problem has no maximizer in $H(\operatorname{div};\Omega)$, but $\eta_{\rm gap}^2$ is still a computable upper bound for the energy error and can drive adaptive refinement.

\section{The discrete problem}\label{sec:discrete_problem}

We let the discrete data $f_h\in \mathcal{L}^0(\mathcal{T}_h)$, $u_D^h\in\mathcal{L}^0(\mathcal{S}_h^{\partial})$, and $\widetilde{\chi}_h,\widetilde{\xi}_h\in \mathcal{S}^{1,\mathrm{cr}}(\mathcal{T}_h)$ be approximations of  $f \in L^2(\Omega)$,  $u_D \in H^{\frac{1}{2}}(\partial\Omega)$ and $\chi,\xi \in H^{1}(\Omega)$, respectively. Then, the discrete obstacle problem is given via the minimization of the functional $I_h^{\mathrm{cr}}:\mathcal{S}^{1,\mathrm{cr}}(\mathcal{T}_h)\to\mathbb{R}\cup\{+\infty\}$ defined, for every $v_h\in\mathcal{S}^{1,\mathrm{cr}}(\mathcal{T}_h)$, by
\begin{equation}\label{eq:dcr_primal}
    I_h^{\mathrm{cr}}(v_h):=\frac{1}{2}\|\nabla_h v_h\|^2_{L^2(\Omega)}-( f_h,\Pi_hv_h)_{\Omega}+I_+^{\Omega}(\Pi_h(\widetilde{\xi}_h-v_h))+I_+^{\Omega}(\Pi_h(v_h-\widetilde{\chi}_h))+I_{\{u_D^h\}}^{\partial\Omega}(\pi_h v_h),
\end{equation}
where $f_h:=\Pi_h f$, $u_D^h:=\pi_h u_D$, $\widetilde{\chi}_h:=\Pi_h^{\mathrm{cr}} \chi$ and $\widetilde{\xi}_h:=\Pi_h^{\mathrm{cr}} \xi$. We will denote $\chi_h:=\Pi_h\widetilde{\chi}_h$ and $\xi_h:=\Pi_h\widetilde{\xi}_h$. Define the admissible set 
\[
K_h = \cbr{ v_h \in \mathcal{S}^{1,\mathrm{cr}}(\mathcal{T}_h)\, | \, \chi_h\leq \Pi_hv_h\leq \xi_h,\quad \pi_hv_h=u_D^h}.
\]

\begin{lemma}[Admissibility of the interpolant]\label{lem:admissibility_interpolant} For every $v\in K$, there holds $\Pi_h^{\mathrm{cr}}v\in K_h$.
\end{lemma}

\begin{proof}
    For $v\in H^1(\Omega)$ and $T\in\mathcal{T}_h$, since $\Pi_h^{\mathrm{cr}}$ is affine on $T$ and the barycentric facet rule is exact for affine functions, $\Pi_h\Pi_h^{\mathrm{cr}}v|_T$ is monotone in $v$. Hence $\chi\leq v \leq \xi$ a.e. implies $\chi_h=\Pi_h\Pi_h^{\mathrm{cr}}\chi\leq \Pi_h\Pi_h^{\mathrm{cr}}v\leq \Pi_h\Pi_h^{\mathrm{cr}}\xi=\xi_h$. The boundary condition follows from \eqref{eq:CR-comm-trace}:
    \[\pi_h\Pi_h^{\mathrm{cr}}v=\pi_hv=\pi_hu_D=u_D^h \text{ on } \partial\Omega.\]
    This completes the proof.    
\end{proof}

\begin{lemma}[Discrete well-posedness] The set $K_h\not=\emptyset$, and $I_h^{cr}$ admits a unique minimizer $u_h\in K_h$.   
\end{lemma}

\begin{proof}
$\Pi_h^{\mathrm{cr}}u\in K_h$ by Lemma~\ref{lem:admissibility_interpolant}; therefore, $K_h$ is a nonempty closed convex subset of the finite-dimensional space $\mathcal{S}^{1,\mathrm{cr}}(\mathcal{T}_h)$ and $I_h^{\mathrm{cr}}$ is continuous and convex on it. For $v_h\in K_h$, $v_h-\Pi_h^{cr}u\in \mathcal{S}^{1,\mathrm{cr}}_0(\mathcal{T}_h)$, so the discrete Poincar\'e inequality gives coercivity. Strict convexity follows as in Theorem~\ref{thm:primal_existence}.
\end{proof}

As in Theorem~\ref{thm:primal_existence}, we have the following result for the discrete problem.

\begin{lemma}[Variational Inequality]
     The functional $I_h^{\rm cr}$ admits a unique minimizer $u_h \in K_h$. Furthermore,
  $u_h\in K_h$ is the discrete primal solution if and only if
  \begin{equation}\label{eq:dcr_var_inequality}
      (\nabla_h u_h,\nabla_h(v_h-u_h))_\Omega\geq (f_h,\Pi_h(v_h-u_h))_\Omega\quad\forall\,v_h\in K_h.
  \end{equation}
\end{lemma}

Enforcing the elementwise obstacle constraints with Lagrange multipliers leads to the following discrete KKT system, whose multipliers are used below to construct the discrete dual solution.
\begin{lemma}[The discrete KKT multipliers]\label{lem:KKT}
    A function $u_h\in\mathcal{S}^{1,\mathrm{cr}}(\mathcal{T}_h)$ is the solution of~\eqref{eq:dcr_primal} if and only if there exist $\mu^+_h,\mu^-_h\in \mathcal{L}^0(\mathcal{T}_h)$ such that
    \begin{subequations}\label{eq:KKT}
    \begin{align}
        (\nabla_h u_h,\nabla_h r_h )_\Omega-(f_h,\Pi_h r_h)_\Omega+(\mu_h^+-\mu_h^-,\Pi_hr_h)_\Omega&=0\quad \forall\,r_h\in\mathcal{S}^{1,\mathrm{cr}}_0(\mathcal{T}_h),\label{eq:KKT1}\\
        \mu_h^+(\Pi_h u_h-\xi_h)&=0\quad \text{ a.e. in } \Omega, \label{eq:KKT2}\\
        \mu_h^-(\chi_h-\Pi_h u_h)&=0\quad \text{ a.e. in } \Omega, \label{eq:KKT3}\\
        \mu_h^\pm&\geq 0\quad\text{ a.e. in } \Omega, \label{eq:KKT4}\\
        \chi_h\le\Pi_hu_h\le\xi_h \text{ a.e. in }\Omega,\qquad \pi_hu_h&=u_D^h \quad\text{ on }\partial\Omega.\label{eq:KKT5}
    \end{align}
    \end{subequations}
\end{lemma}
\begin{proof}
Let $u_h$ be the solution of~\eqref{eq:dcr_primal}, let
$\mathcal{K}:=\mathcal{L}^0(\mathcal{T}_h)^2\times\mathcal{L}^0(\mathcal{S}_h^{\partial})$ with the $L^2$ inner
products, and set
\[
\begin{aligned}
    J_h(v_h) &:= \frac12\|\nabla_hv_h\|^2_{L^2(\Omega)}-(f_h,\Pi_hv_h)_\Omega, \quad v_h \in \mathcal{S}^{1,\mathrm{cr}}(\mathcal{T}_h), \\
    L(v_h) &:=(\Pi_hv_h,\Pi_hv_h,\pi_hv_h), \quad v_h \in \mathcal{S}^{1,\mathrm{cr}}(\mathcal{T}_h),\\
    g(y_1,y_2,y_3) &:= I_+^{\Omega}(\xi_h-y_1)+I_+^{\Omega}(y_2-\chi_h)+I_{\{u_D^h\}}^{\partial\Omega}(y_3),  \quad y_1,y_2,y_3 \in \mathcal{L}^0(\mathcal{T}_h)^2\times\mathcal{L}^0(\mathcal{S}_h^{\partial}).
\end{aligned}
\]
Then, $I_h^{\mathrm{cr}}=J_h+g\circ L$, where $J_h$ is convex and differentiable and $g$ is polyhedral
on the finite-dimensional space $\mathcal{K}$. Since $\operatorname{dom}J_h=\mathcal{S}^{1,\mathrm{cr}}(\mathcal{T}_h)$,
and
$K_h\neq\emptyset$ (which holds by Lemma~\ref{lem:admissibility_interpolant}) by
\cite[Thm.~27.2(b)]{bauschke2017convex}, there is $(v_1,v_2,v_3)\in\partial g(Lu_h)$ with
$-L^*(v_1,v_2,v_3)=\nabla J_h(u_h)$. Since $g$ is an indicator function, $\partial g(Lu_h)\neq\emptyset$
implies~\eqref{eq:KKT5}, and with $\mu_h^+=v_1$, $\mu_h^-=-v_2$ the inclusion
$(v_1,v_2,v_3)\in\partial g(Lu_h)$ gives~\eqref{eq:KKT2}--\eqref{eq:KKT4}. Testing
$-L^*(v_1,v_2,v_3)=\nabla J_h(u_h)$ with $r_h\in\ker\pi_h=\mathcal{S}^{1,\mathrm{cr}}_0(\mathcal{T}_h)$
gives~\eqref{eq:KKT1}.

Conversely, let $u_h$ and $\mu_h^\pm$ satisfy~\eqref{eq:KKT1}--\eqref{eq:KKT5}. By~\eqref{eq:KKT5},
$u_h\in K_h$. Let $v_h\in K_h$. Then $\pi_hv_h=\pi_hu_h=u_D^h$, so
$v_h-u_h\in\mathcal{S}^{1,\mathrm{cr}}_0(\mathcal{T}_h)$, and the convexity of $J_h$ together
with~\eqref{eq:KKT1} gives
\begin{align*}
J_h(v_h)-J_h(u_h)& \ge (\nabla_hu_h,\nabla_h(v_h-u_h))_\Omega-(f_h,\Pi_h(v_h-u_h))_\Omega
\\&=(\mu_h^+,\Pi_h(u_h-v_h))_\Omega+(\mu_h^-,\Pi_h(v_h-u_h))_\Omega .
\end{align*}
By~\eqref{eq:KKT2} and~\eqref{eq:KKT4}, $\mu_h^+\ge0$, and $\mu_h^+\neq0$ only where
$\Pi_hu_h=\xi_h\ge\Pi_hv_h$; by~\eqref{eq:KKT3} and~\eqref{eq:KKT4}, $\mu_h^-\ge0$, and $\mu_h^-\neq0$
only where $\Pi_hu_h=\chi_h\le\Pi_hv_h$. Hence both terms are non-negative, and
$I_h^{\mathrm{cr}}(v_h)=J_h(v_h)\ge J_h(u_h)=I_h^{\mathrm{cr}}(u_h)$ for all $v_h\in K_h$. Since
$I_h^{\mathrm{cr}}=+\infty$ outside $K_h$, $u_h$ minimizes $I_h^{\mathrm{cr}}$, so it is the solution
of~\eqref{eq:dcr_primal}.
\end{proof}
\subsection{The discrete (Fenchel) dual problem}
In this subsection, we will show that a dual problem of \eqref{eq:dcr_primal} is given via the maximization of the functional $D_h^{\mathrm{rt}}:\mathcal{RT}^0(\mathcal{T}_h)\to \mathbb{R}$ defined, for every $y_h\in \mathcal{RT}^0(\mathcal{T}_h)$, by
\begin{equation}\label{eq:dcr_dual}
    D_h^{\mathrm{rt}}(y_h)=-\frac{1}{2}\|\Pi_h y_h\|^2_{L^2(\Omega)}- (\operatorname{div}y_h+f_h,\eta_h(\operatorname{div}y_h)\,)_{\Omega}+(u_D^h,y_h\cdot n)_{\partial\Omega},
\end{equation}
where, in analogy with \eqref{eq:eta_def}, we define locally for $T \in \mathcal{T}_h$:
$$
\eta_h(\operatorname{div}y_h)|_T := \begin{cases}
			\xi_h|_T, & \text{if } \operatorname{div}y_h+f_h\geq 0,\\
            \chi_h|_T, & \text{otherwise.}
		 \end{cases}
$$
\subsubsection{Weak Duality}
We introduce the \emph{discrete primal-dual gap estimator} $\eta_{\rm gap,h}^2: K_h \times \mathcal{RT}^0(\mathcal{T}_h) \to \mathbb{R}$, defined by
\[
\eta_{\rm gap,h}^2(v_h,y_h) = I_h^{\mathrm{cr}}(v_h) - D_h^{\mathrm{rt}}(y_h).
\]
The following result characterizes $\eta_{\rm gap,h}^2$ and establishes discrete weak duality. The former will be particularly useful in deriving an a priori error estimate.

\begin{lemma}\label{lem:dcr_weak_duality}
For every $v_h \in K_h$ and $y_h\in \mathcal{RT}^0(\mathcal{T}_h)$, the following decomposition holds:
\begin{equation}\label{eq:dcr_gap}
    \eta_{\rm gap,h}^2(v_h,y_h) =\frac{1}{2} \|\nabla_h v_h-\Pi_hy_h\|^2_{L^2(\Omega)} +(\operatorname{div}y_h+f_h,\eta_h(\operatorname{div}y_h)-\Pi_hv_h)_{\Omega}\geq 0.
\end{equation}
Consequently, discrete weak duality holds:
\begin{equation}\label{eq:dct_weak_duality}\inf_{v_h\in \mathcal{S}^{1,\mathrm{cr}}(\mathcal{T}_h)}I_h^{\mathrm{cr}}(v_h)\geq \sup_{y_h\in \mathcal{RT}^{0}(\mathcal T_{h})}D_h^{\mathrm{rt}}(y_h).\end{equation}
\end{lemma}
\begin{proof}
We proceed analogously to the proof of Lemma~\ref{lem:continuous_gap}. Let $v_h\in K_h$, $y_h\in \mathcal{RT}^{0}(\mathcal T_{h})$. Then,
\begin{align*}
    \eta^2_{\rm gap,h}(v_h,y_h)&=\frac{1}{2}\|\nabla_h v_h\|_{L^2(\Omega)}^2-(f_h,\Pi_hv_h)_{\Omega}+\frac{1}{2}\|\Pi_h y_h\|^2_{L^2(\Omega)}+(\operatorname{div}y_h+f_h,\eta_h(\operatorname{div}y_h))_{\Omega}\\&\quad-(u_D^h,y_h\cdot n)_{\partial\Omega}
    \\&=\frac{1}{2} \|\nabla_h v_h-\Pi_hy_h\|^2_{L^2(\Omega)} - (f_h ,\Pi_hv_h)_{\Omega} +( \Pi_hy_h,\nabla_h v_h)_{\Omega}+ (\operatorname{div}y_h+f_h,\eta_h(\operatorname{div}y_h))_{\Omega}\\&\quad-(u_D^h,y_h\cdot n)_{\partial\Omega}.
\end{align*}
By discrete integration by parts \eqref{eq:discrete-IBP}, we get
\begin{align*}
    \eta^2_{\rm gap,h}(v_h,y_h)&=\frac{1}{2} \|\nabla_h v_h-\Pi_hy_h\|^2_{L^2(\Omega)} +(\operatorname{div}y_h+f_h,\eta_h(\operatorname{div}y_h)-\Pi_hv_h)_{\Omega}
\end{align*}
as desired. The first term is nonnegative. For the second, fix a cell $T\in\mathcal T_h$; both $\operatorname{div}y_h+f_h$ and $\Pi_h v_h$ are constant on $T$. If $(\operatorname{div}y_h+f_h)|_T\ge 0$ then $\eta_h(\operatorname{div}y_h)|_T=\xi_h|_T\ge\Pi_h v_h|_T$, so the product is $\ge 0$; if $(\operatorname{div}y_h+f_h)|_T<0$ then $\eta_h(\operatorname{div}y_h)|_T=\chi_h|_T\le\Pi_h v_h|_T$, so again the product is $\ge 0$. Here we used $\chi_h\le\Pi_h v_h\le\xi_h$, valid because $v_h\in K_h$. Summing over $T$ gives the nonnegativity. Therefore, for any $v_h\in K_h$, $y_h\in \mathcal{RT}^0(\mathcal{T}_h)$,
\[I_h^{\mathrm{cr}}(v_h)-D_h^{\mathrm{rt}}(y_h)\geq 0,\]
from which \eqref{eq:dct_weak_duality} follows.
\end{proof}
\subsubsection{Strong Duality}

To obtain a discrete analogue of the identity in Theorem~\ref{thm:primal-dual-error-identity}, weak duality \eqref{eq:dct_weak_duality} is not enough: we need discrete strong duality. We would also like to avoid solving an additional system for the dual problem. Pairing Crouzeix--Raviart elements for the primal problem with Raviart--Thomas elements for the dual problem achieves both: the discrete dual solution is recovered from the discrete primal solution by a Marini formula \cite{Marini85} at no additional cost.

\begin{theorem}[Existence of a dual solution and strong duality]\label{lem:discrete_strong_duality} Let $u_
h$ be the discrete primal solution and $\lambda_h=\mu_h^+-\mu_h^-$ a multiplier of Lemma~\ref{lem:KKT}. Then there exists $z_h\in \mathcal{RT}^0(\mathcal{T}_h)$ with 
\begin{equation}\label{eq:dcr_relation}
    \Pi_h z_h=\nabla_h u_h,\quad \operatorname{div}z_h=\lambda_h-f_h
\end{equation}
which solves the discrete dual problem. Moreover, $z_h$ is given by the explicit formula
\begin{equation}\label{eq:marini_formula}
    z_h=\nabla_h u_h+\frac{\lambda_h-f_h}{d}(\operatorname{id}_{\mathbb{R}^d}-\Pi_h \operatorname{id}_{\mathbb{R}^d}),
\end{equation} 
discrete strong duality holds, \begin{equation}\label{eq:dcr_strong_duality}I_h^{\mathrm{cr}}(u_h)=D_h^{\mathrm{rt}}(z_h)=\sup_{y_h \in \mathcal{RT}^0(\mathcal{T}_h)} D_h^{\mathrm{rt}}(y_h)
\end{equation} and $(u_h,z_h)$ satisfies 
\begin{equation}\label{eq:dcr_optimallity_condition}0=   \bigl(\operatorname{div}z_h+f_h\bigr)\bigl(\eta_h(\operatorname{div}z_h)-\Pi_hu_h\bigr).\end{equation}
\end{theorem}
\begin{proof}
Let $\tilde{z}_h\in \mathcal{RT}^0(\mathcal{T}_h)$ be the field from Lemma~\ref{lem:disc-lifting} with data $\overline{z}_h=\nabla_h u_h$ and $g_h=\lambda_h-f_h$, where the compatibility condition \eqref{eq:compat-lift} is \eqref{eq:KKT1}. Define $z_h$ by \eqref{eq:marini_formula}. On each $T\in\mathcal{T}_h$ both $z_h|_T$ and $\tilde{z}_h|_T$ lie in $\mathbb{P}^{0}(T)^{d}\oplus\bm{x}\,\mathbb{P}^{0}(T)$, have divergence $\lambda_h-f_h$ and mean $\nabla_h u_h$, so $z_h=\tilde{z}_h\in\mathcal{RT}^0(\mathcal{T}_h)$.

Fix a cell $T$. By \eqref{eq:KKT4}, if $\lambda_h|_T>0$, then $\mu_h^+|_T>0$, so by \eqref{eq:KKT2} $\Pi_h u_h|_T=\xi_h|_T$, while $\operatorname{div} z_h|_T+f_h|_T=\lambda_h|_T>0$ gives $\eta_h(\operatorname{div} z_h)|_T=\xi_h|_T=\Pi_h u_h|_T$. If $\lambda_h|_T<0$ the symmetric argument gives $\eta_h(\operatorname{div} z_h)|_T=\chi_h|_T=\Pi_h u_h|_T$. If $\lambda_h|_T=0$, then $(\operatorname{div} z_h+f_h)|_T=0$. In all cases $$\bigl(\operatorname{div}z_h+f_h\bigr)\bigl(\eta_h(\operatorname{div}z_h)-\Pi_hu_h\bigr)=0,$$
so $$\eta_{\rm gap,h}^2(u_h,z_h)=I_h^{\mathrm{cr}}(u_h)-D_h^{\mathrm{rt}}(z_h)=0$$
by \eqref{eq:dcr_gap}. With Lemma~\ref{lem:dcr_weak_duality} this proves strong duality and that $z_h$ maximizes $D_h^{rt}$.  
\end{proof}

As in Lemma~\ref{lem:convexity_measures}, we define $\rho_{I,h}^2:K_h\to\mathbb{R}$ and $\rho_{-D,h}^2:\mathcal{RT}^0(\mathcal{T}_h)\to\mathbb{R}$ as $\rho_{I,h}^2(v_h)=I_h^{\mathrm{cr}}(v_h)-I_h^{\mathrm{cr}}(u_h)\geq 0$ and $\rho_{-D,h}^2(y_h)=D_h^{\mathrm{rt}}(z_h)-D_h^{\mathrm{rt}}(y_h)$, where $u_h$ is the discrete primal solution and $z_h$ is the discrete dual solution from Theorem~\ref{lem:discrete_strong_duality}.

\begin{lemma}[Discrete optimal strong convexity measures]\label{lem:dis-convexity_measures}
    For every $v_h \in K_h$ and $y_h \in \mathcal{RT}^0(\mathcal{T}_h)$, we have that 
    \begin{align}
    \rho_{I,h}^2(v_h) &= \frac{1}{2} \|\nabla_h (v_h-u_h)\|^2_{L^2(\Omega)} +  (\operatorname{div}z_h+f_h,\Pi_h(u_h-v_h))_{\Omega}, \\
    \rho_{-D,h}^2(y_h) &= \frac{1}{2}\|\Pi_h(y_h-z_h)\|^2_{L^2(\Omega)}+ (\operatorname{div}y_h+f_h,\eta_h(\operatorname{div}y_h)-\Pi_hu_h)_{\Omega},
    \end{align}
    and both remainder terms are non-negative.
\end{lemma}
\begin{proof} First,
    \begin{align*}
        \rho_{I,h}^2(v_h) &= I_h^{\mathrm{cr}}(v_h) - I_h^{\mathrm{cr}}(u_h)
        \\&=\frac{1}{2} \|\nabla_h v_h\|^2_{L^2(\Omega)} - (f_h ,\Pi_hv_h)_{\Omega}-\frac{1}{2} \|\nabla_h u_h\|^2_{L^2(\Omega)} + ( f_h ,\Pi_hu_h)_{\Omega}
        \\&=\frac{1}{2} \|\nabla_h (v_h-u_h)\|^2_{L^2(\Omega)}+( \nabla_h v_h,\nabla_h u_h)_{\Omega} - ( f_h, \Pi_hv_h)_{\Omega}- \|\nabla_h u_h\|^2_{L^2(\Omega)} + ( f_h ,\Pi_hu_h)_{\Omega}
        \\&=\frac{1}{2} \|\nabla_h (v_h-u_h)\|^2_{L^2(\Omega)}+(\nabla_h (v_h-u_h),\nabla_h u_h )_{\Omega}- ( f_h ,\Pi_h(v_h-u_h))_{\Omega}.
    \end{align*}%
    By the discrete convex optimality condition \eqref{eq:dcr_relation}, we obtain that
    \begin{align*}
        \rho_{I,h}^2(v_h) &=\frac{1}{2} \|\nabla_h (v_h-u_h)\|^2_{L^2(\Omega)}+( \nabla_h (v_h-u_h),\Pi_hz_h)_{\Omega} - ( f_h ,\Pi_h(v_h-u_h))_{\Omega}
        \\&=\frac{1}{2} \|\nabla_h (v_h-u_h)\|^2_{L^2(\Omega)}-(\Pi_h(v_h-u_h),\operatorname{div}z_h)_{\Omega} - ( f_h ,\Pi_h(v_h-u_h))_{\Omega}
        \\&=\frac{1}{2} \|\nabla_h (v_h-u_h)\|^2_{L^2(\Omega)} +  (\operatorname{div}z_h+f_h,\Pi_h(u_h-v_h))_{\Omega}.
    \end{align*}%
    Next,
    \begin{align*}
        \rho_{-D,h}^2(y_h) &= -D_h^{\mathrm{rt}}(y_h) + D_h^{\mathrm{rt}}(z_h)
        \\&= \frac{1}{2}\|\Pi_hy_h\|^2_{L^2(\Omega)}+ (\operatorname{div}y_h+f_h,\eta_h(\operatorname{div}y_h) \,)_{\Omega}-(u_D^h,y_h\cdot n)_{\partial\Omega}-\frac{1}{2}\|\Pi_hz_h\|^2_{L^2(\Omega)}\\&-(\operatorname{div}z_h+f_h,\eta_h (\operatorname{div}z_h) \,)_{\Omega}+(u_D^h,z_h\cdot n)_{\partial\Omega}.
    \end{align*}
    Reordering the terms, we get
     \begin{align*}
        \rho_{-D,h}^2(y_h) &=  \frac{1}{2}\|\Pi_h(z_h-y_h)\|^2_{L^2(\Omega)}+(\Pi_hz_h,\Pi_hy_h)_{\Omega}+ (\operatorname{div}y_h+f_h,\eta_h(\operatorname{div}y_h) \,)_{\Omega}-\|\Pi_hz_h\|^2_{L^2(\Omega)}\\&\quad-(\operatorname{div}z_h+f_h,\eta_h (\operatorname{div}z_h) \,)_{\Omega}+(u_D^h,(z_h-y_h)\cdot n)_{\partial\Omega}\\&=\frac{1}{2}\|\Pi_h(z_h-y_h)\|^2_{L^2(\Omega)}-( \nabla_h u_h,\Pi_h(z_h-y_h))_{\Omega}+ (\operatorname{div}y_h+f_h,\eta_h(\operatorname{div}y_h) \,)_{\Omega}\\&\quad- (\operatorname{div}z_h+f_h,\eta_h (\operatorname{div}z_h)\,)_{\Omega}+(u_D^h,(z_h-y_h)\cdot n)_{\partial\Omega}.
    \end{align*}
    By discrete integration by parts \eqref{eq:discrete-IBP}, we get
     \begin{align*}
        \rho_{-D,h}^2(y_h) &=  \frac{1}{2}\|\Pi_h(z_h-y_h)\|^2_{L^2(\Omega)}+( \Pi_hu_h,\operatorname{div}z_h-\operatorname{div}y_h)_{\Omega}+(\operatorname{div}y_h+f_h,\eta_h(\operatorname{div}y_h) \,)_{\Omega}\\&\quad- (\operatorname{div}z_h+f_h,\eta_h (\operatorname{div}z_h) \,)_{\Omega}\\&=\frac{1}{2}\|\Pi_h(z_h-y_h)\|^2_{L^2(\Omega)}+( \Pi_hu_h,\operatorname{div}z_h-\operatorname{div}y_h)_{\Omega}+(\operatorname{div}y_h+f_h,\eta_h(\operatorname{div}y_h) \,)_{\Omega}\\&\quad- (\operatorname{div}z_h+f_h,\Pi_hu_h)_{\Omega},
    \end{align*}
    where in the last step we have used the discrete optimality condition \eqref{eq:dcr_optimallity_condition}. Consequently, we have
     \begin{align*}
        \rho_{-D,h}^2(y_h) &=\frac{1}{2}\|\Pi_h(z_h-y_h)\|^2_{L^2(\Omega)}- (\operatorname{div}y_h+f_h,\Pi_hu_h)_{\Omega}+(\operatorname{div}y_h+f_h,\eta_h(\operatorname{div}y_h) \,)_{\Omega}\\&=\frac{1}{2}\|\Pi_h(y_h-z_h)\|^2_{L^2(\Omega)}+(\operatorname{div}y_h+f_h,\eta_h(\operatorname{div}y_h)-\Pi_hu_h)_{\Omega}.
    \end{align*}
For the signs, recall $\operatorname{div}z_h+f_h=\lambda_h=\mu_h^+-\mu_h^-$. On an element with $\lambda_h|_T>0$ we have $\mu_h^+>0$, so $\Pi_h u_h|_T=\xi_h|_T\geq \Pi_h v_h|_T$ by \eqref{eq:KKT2}. On an element with $\lambda_h|_T<0$, similarly $\Pi_h u_h|_T=\chi_h|_T\leq \Pi_h v_h|_T$. Hence $(\operatorname{div}z_h+f_h,\Pi_h(u_h-v_h))_{\Omega}\geq 0$. The second remainder is nonnegative by the same argument used in the proof of Lemma~\ref{lem:dcr_weak_duality}.
\end{proof}

The following result provides the sought analogue of Theorem~\ref{thm:primal-dual-error-identity}.

\begin{theorem}[Discrete a posteriori identity]
\label{thm:dcr_aposteriori_id} Define $\rho^2_{\text{tot},h}(v_h,y_h)=\rho^2_{I,h}(v_h)+\rho^2_{-D,h}(y_h)$.
For every $v_h\in K_h$ and every
$y_h\in \mathcal{RT}^0(\mathcal{T}_h)$,
\[
   \rho^2_{\text{tot},h}(v_h,y_h)
   = \eta^2_{\text{gap},h}(v_h,y_h).
\]
\end{theorem}

\begin{proof}
By~\eqref{eq:dcr_strong_duality}, $ I_h^{\mathrm{cr}}(u_h)=D_h^{\mathrm{rt}}(z_h)$, hence
\[
   \rho^2_{\text{tot},h}(v_h,y_h)
   = [ I_h^{\mathrm{cr}}(v_h)- I_h^{\mathrm{cr}}(u_h)] + [D_h^{\mathrm{rt}}(z_h)-D_h^{\mathrm{rt}}(y_h)]
   =  I_h^{\mathrm{cr}}(v_h) - D_h^{\mathrm{rt}}(y_h)
   = \eta^2_{\text{gap},h}(v_h,y_h). \qedhere
\]
\end{proof}
\subsection{A priori error analysis}
Throughout this subsection, $\lambda:=\Delta u+f$, $\lambda^\pm:=\max\{\pm \lambda,0\}$, $A^+:=\{u=\xi\}$ and $A^-:=\{u=\chi\}$. We denote by $\mathcal{T}_h^\Gamma$ the set of elements cut by a contact set, that is, those with $0<|T\cap A^+|<|T|$ or $0<|T\cap A^-|<|T|$, and $\Omega_h^\Gamma:=\cup_{T\in\mathcal{T}_h^\Gamma}T$.

We now derive an a priori error estimate based on the identity found in Theorem~\ref{thm:dcr_aposteriori_id}. We note that,
for the double obstacle problem, Wang \cite{Wang13} established optimal a priori estimates for a family of DG schemes under $u,\chi,\xi\in H^2(\Omega)$. The proof there partitions the mesh into elements meeting at most one of the two contact sets, which requires the obstacles to be separated. Our result below does not require separation of the obstacles and extends the estimate to $u\in H^{1+s}(\Omega)$, with $s\in(\tfrac12,1]$.

\begin{theorem}[A priori error estimates]\label{thm:disc-apriori}
Let $(u,z)$ be the continuous primal dual pair of Theorem~\ref{thm:cts_duality}, let $s\in(\frac12,1]$ and $t\in[0,1]$, and assume
\begin{equation}
    u\in H^{1+s}(\Omega),\quad \Delta u\in L^2(\Omega),\quad \xi-u,u-\chi\in H^{1+t}(\Omega).
\end{equation}
Then $\lambda=\Delta u+f\in L^2(\Omega)$, and there are constants $C_1,C_2>0$, depending only on $d,s,t$ and the shape regularity of $\{\mathcal{T}_h\}_{h>0}$, such that
\begin{equation}\label{eq:apriori_bound}
    \rho^2_{\text{tot},h}\bigl(\Pi_h^{\mathrm{cr}} u,\Pi_h^{\mathrm{rt}}z\bigr)
  \leq 
   C_1h^{2s}|u|^2_{H^{1+s}(\Omega)}+C_2h^{1+t}\|\lambda\|_{L^2(\Omega_h^\Gamma)} \big(|\xi-u|_{H^{1+t}(\Omega)}+|u-\chi|_{H^{1+t}(\Omega)}\big).
\end{equation}
    
\end{theorem}
\begin{proof}
    By Lemma~\ref{lem:admissibility_interpolant}, $\Pi_h^{\mathrm{cr}}u\in K_h$. Theorem~\ref{thm:dcr_aposteriori_id} gives $\rho^2_{\text{tot},h}\bigl(\Pi_h^{\mathrm{cr}} u,\Pi_h^{\mathrm{rt}}z\bigr)=\eta^2_{\text{gap},h}(\Pi_h^{\mathrm{cr}} u,\Pi_h^{\mathrm{rt}}z)=I_h^1+I_h^2
$ with
$$
    I_h^1:=\frac{1}{2} \|\nabla_h \Pi_h^{\mathrm{cr}} u-\Pi_h\Pi_h^{\mathrm{rt}}z\|^2_{L^2(\Omega)},\quad 
    I_h^2:=(\operatorname{div}\Pi_h^{\mathrm{rt}}z+f_h,\eta_h(\operatorname{div}\Pi_h^{\mathrm{rt}}z)-\Pi_h\Pi_h^{\mathrm{cr}} u)_{\Omega}.
$$
From \eqref{eq:CR-comm-grad}, $\nabla_h \Pi_h^{\mathrm{cr}} u = \Pi_h \nabla u = \Pi_h z$. Then, by Lemma~\ref{lem:RT-qi},
\begin{align*}
    I_h^1&=\frac{1}{2} \|\Pi_h z-\Pi_h\Pi_h^{\mathrm{rt}}z\|^2_{L^2(\Omega)}\leq \frac{1}{2} \| z-\Pi_h^{\mathrm{rt}}z\|^2_{L^2(\Omega)}\leq Ch^{2s}|z|^2_{H^s(\Omega)}.
\end{align*}
 On the other hand, to bound $I_h^2$ we use the optimality condition \eqref{eq:cts_optimality_2}. Since $\lambda=\operatorname{div}z+f$, by \eqref{eq:RT-comm-div}, $\operatorname{div}\Pi_h^{\mathrm{rt}}z+f_h=\Pi_h \lambda$. Consequently, we can rewrite $I_h^2$ as
 \[I_h^2=(\Pi_h\lambda,\eta_h(\operatorname{div}\Pi_h^{\mathrm{rt}}z)-\Pi_h\Pi_h^{\mathrm{cr}} u)_{\Omega}.\]
 We also define
 \begin{equation}\label{eq:eta*_def}
\eta^*|_T=\begin{cases}
			\xi(x), & \text{if } \Pi_h\lambda\geq 0 , \\
            \chi(x), & \text{otherwise.}
		 \end{cases}
\end{equation}
Since $\xi_h=\Pi_h\Pi_h^{\mathrm{cr}}\xi$ and $\chi_h=\Pi_h\Pi_h^{\mathrm{cr}}\chi$, we have $\eta_h(\operatorname{div}\Pi_h^{\mathrm{rt}}z)=\Pi_h\Pi_h^{\mathrm{cr}}\eta^*$, where $\Pi_h^{\mathrm{cr}}$ is applied elementwise; hence
\[I_h^2=(\Pi_h\lambda,\Pi_h\Pi_h^{\mathrm{cr}} (\eta^*-u))_{\Omega}.\] 
Setting $w:=\eta^*-u$, we obtain 
\[I_h^2=(\lambda,\Pi_h\Pi_h^{\mathrm{cr}} w)_{\Omega}.\]
We distinguish three cases, depending on the sign of $\Pi_h\lambda$:
\begin{enumerate}[label=(\roman*)]
\item $\Pi_h\lambda|_T=0$. In this case, $I_h^2|_T=0$.
\item $\Pi_h\lambda|_T>0$. Since $w|_T=\xi-u\geq 0$ and 
$\Pi_h\Pi_h^{\mathrm{cr}}$ is order-preserving, we have $\Pi_h\Pi_h^{\mathrm{cr}} w\geq 0$. If $|T\setminus A^+|=0$, then $w=0$ a.e. on $T$ and therefore $I_h^2|_T=0$. Otherwise $|T\setminus A^+|>0$; moreover, $\Pi_h\lambda|_T>0$ forces $\lambda>0$ on a subset of $T$ of positive measure, on which $u=\xi$ by Corollary~\ref{cor:cts_complementarity}, so that $|T\cap A^+|>0$ and hence $T\in \mathcal{T}_h^\Gamma$.
\item $\Pi_h\lambda|_T<0$. This is symmetric to $(ii)$, with $w|_T=\chi-u\leq 0$; therefore, $\Pi_h\Pi_h^{\mathrm{cr}} w\leq 0$. If $|T\setminus A^-|=0$, then $w=0$ a.e. on $T$ and therefore $I_h^2|_T=0$. Otherwise $|T\setminus A^-|>0$, and as in $(ii)$, $\Pi_h\lambda|_T<0$ and Corollary~\ref{cor:cts_complementarity} give $|T\cap A^-|>0$, so that  $T\in \mathcal{T}_h^\Gamma$.
\end{enumerate}
Consequently, $I_h^2=\sum_{T\in \mathcal{T}_h^\Gamma}(\lambda,\Pi_h\Pi_h^{\mathrm{cr}} w)_{T}$ and each summand is non-negative. Now fix $T\in \mathcal{T}_h^\Gamma$ in case $(ii)$ (case $(iii)$ is identical). First, since $u=\xi$ wherever $\lambda>0$ (Corollary~\ref{cor:cts_complementarity}), $\lambda^+ w=0$ a.e. on $T$. Second, $\lambda^+ \nabla w=0$ a.e. on $T$ since $w=0$ on $\{\lambda>0\}$. Since $\Pi_h\Pi_h^{\mathrm{cr}} w\geq 0$ on $T$,
\[(\lambda,\Pi_h\Pi_h^{\mathrm{cr}} w)_{T}\leq(\lambda^+,\Pi_h\Pi_h^{\mathrm{cr}} w)_{T}=(\lambda^+,\Pi_h\Pi_h^{\mathrm{cr}} w-w)_{T}, \]
where the last step uses $\lambda^+w=0$. Using that $\Pi_h\Pi_h^{\mathrm{cr}} w-\Pi_h^{\mathrm{cr}}w=-\Pi_h\nabla w\cdot(x-x_T)$ on $T$, where $x_T$ is the barycenter, we obtain
\begin{align*}
    (\lambda,\Pi_h\Pi_h^{\mathrm{cr}} w)_{T}&\leq(\lambda^+,\Pi_h\Pi_h^{\mathrm{cr}} w-\Pi_h^{\mathrm{cr}}w)_{T}+(\lambda^+,\Pi_h^{\mathrm{cr}}w-w)_{T}\\
    &=(\lambda^+,-\Pi_h\nabla w\cdot(x-x_T))_{T}+(\lambda^+,\Pi_h^{\mathrm{cr}}w-w)_{T}\\
    &=(\lambda^+,(\nabla w-\Pi_h\nabla w)\cdot(x-x_T))_{T}+(\lambda^+,\Pi_h^{\mathrm{cr}}w-w)_{T},
\end{align*}
where in the last step we used $\lambda^+ \nabla w=0$ a.e. on $T$. Then, by the Cauchy--Schwarz inequality and \eqref{eq:proj-approx-T} we obtain
\begin{align*}
    (\lambda,\Pi_h\Pi_h^{\mathrm{cr}} w)_{T}&\leq\|\lambda\|_{L^2(T)}\left(\|w-\Pi_{h}^{\mathrm{cr}}w\|_{L^{2}(T)}
  +h_{T}\|\nabla w-\Pi_{h}\nabla w\|_{L^{2}(T)}\right)\\&\leq C h_T^{1+t}\|\lambda\|_{L^2(T)}|w|_{H^{1+t}(T)},
\end{align*}
where the last inequality comes from \eqref{eq:CR-approx-vol} and \eqref{eq:CR-comm-grad}. On each element $w$ is either $\xi-u$ or $\chi-u$, so $|w|_{H^{1+t}(T)}\leq |\xi-u|_{H^{1+t}(T)}+|u-\chi|_{H^{1+t}(T)}$. Summing over $\mathcal{T}_h^\Gamma$, we obtain 
$$I_h^2\leq Ch^{1+t}\|\lambda\|_{L^2(\Omega_h^\Gamma)}\big(|\xi-u|_{H^{1+t}(\Omega)}+|u-\chi|_{H^{1+t}(\Omega)} \big),$$
which, together with the bound for $I_h^1$, proves \eqref{eq:apriori_bound}. 

\end{proof}
\begin{corollary}\label{cor:dcr_apriori}
Under the assumptions of Theorem~\ref{thm:disc-apriori},
\[\rho^2_{\text{tot},h}\bigl(\Pi_h^{\mathrm{cr}} u,\Pi_h^{\mathrm{rt}}z\bigr)
  \leq 
   Ch^{\min\{2s,1+t\}}\]
where $C$ depends in addition on $|u|_{H^{1+s}},|\xi-u|_{H^{1+t}},|u-\chi|_{H^{1+t}}$ and $\|\lambda\|_{L^2(\Omega_h^\Gamma)}$. In particular, 
\[\|\nabla_h(u-u_h)\|_{L^2(\Omega)}^2+\|\Pi_h(z-z_h)\|_{L^2(\Omega)}^2\leq Ch^{\min\{2s,1+t\}}.\]
Moreover, if $\chi,\xi\in H^{1+s}(\Omega)$, the rate is $h^{2s}$.
\end{corollary}
\begin{proof}
    Apply Lemma~\ref{lem:dis-convexity_measures} with $v_h=\Pi_h^{\mathrm{cr}} u\in K_h$ and $y_h=\Pi_h^{\mathrm{rt}}z$. Both remainders are non-negative, so Theorem~\ref{thm:disc-apriori} and \eqref{eq:apriori_bound} give
    \[\frac{1}{2} \|\nabla_h (\Pi_h^{\mathrm{cr}} u-u_h)\|^2_{L^2(\Omega)}+\frac{1}{2}\|\Pi_h(\Pi_h^{\mathrm{rt}}z-z_h)\|^2_{L^2(\Omega)}\leq \rho^2_{\text{tot},h}\bigl(\Pi_h^{\mathrm{cr}} u,\Pi_h^{\mathrm{rt}}z\bigr)\leq Ch^{\min\{2s,1+t\}}.\]
    By \eqref{eq:CR-comm-grad}, \eqref{eq:cts_optimality_1} and the first identity in \eqref{eq:dcr_relation}, $\Pi_hz-\Pi_hz_h=\Pi_h\nabla u-\nabla_hu_h=\nabla_h(\Pi_h^{\mathrm{cr}} u-u_h)$. The triangle inequality and \eqref{eq:CR-approx-vol} give
    \[\|\nabla_h(u-u_h)\|_{L^2(\Omega)}\leq ch^s|u|_{H^{1+s}(\Omega)}+\|\nabla_h (\Pi_h^{\mathrm{cr}} u-u_h)\|_{L^2(\Omega)},\]
    which concludes the proof.
\end{proof}

\section{Numerical Experiments}\label{sec:numerical_experiments}

We now consider a series of numerical examples that verify the results obtained in Section \ref{sec:discrete_problem} and test the robustness of the proposed algorithms. All the computational components in this framework have been implemented using FEniCSx v0.11 \cite{BarattaEtal2023}. We compute the solution to the KKT system \eqref{eq:KKT} using a primal-dual active set strategy for double-obstacle type problems \cite{KarkkainenEtal2003} (see also Appendix \ref{app:pdas}). 

\subsection{Local estimators and their convergence}

Note that, because $\eta_{\text{gap},h}^2(u_h,z_h)=0$ (by discrete strong duality), the a posteriori error estimators under consideration derive from its continuous counterpart. Specifically, let us first consider the local version derived directly from the characterization of $\eta_{\text{gap}}^2$ in \eqref{eq:def_eta_gap_continuous}, that is:
\begin{equation} \label{eq:eta_local}
    \eta_{gap,T}^2(\overline{u}_h,z_h) = \eta_{gap,1,T}^2(\overline{u}_h,z_h) + \eta_{gap,2,T}^2(\overline{u}_h,z_h),
\end{equation}
where
\begin{align}
    \eta_{gap,1,T}^2(\overline{u}_h,z_h) &= \dfrac{1}{2} \left\| \nabla\overline{u}_h -  z_h \right\|_{L^2(T)}^2, \\
    \label{eq:def_local_eta_gap_2}\eta_{gap,2,T}^2(\overline{u}_h,z_h) &= \left( \mathrm{div} \, z_h + f, \eta(\mathrm{div} \, z_h) - \overline{u}_h \right)_T,
\end{align}
and $\overline{u}_h$ is a conforming postprocessing of $u_h \in \mathcal{S}^{1,\mathrm{cr}}(\mathcal{T}_h)$ that ensures $\overline{u}_h \in K \subset H^1(\Omega)$. In particular, we consider
\begin{equation}
    \overline{u}_h:=\max\{\chi,\min\{\xi,u_{\text{avg}}\}\},
\end{equation}
where $u_\text{avg}$ is obtained from $u_h$ via nodal averaging \cite{Kaltenbach24} (see also \cite{BartelsKaltenbach24,BartelsKaltenbach25b}). Note that the boundary conditions are reimposed on $u_{avg}$ (in now a nodal way) prior to clipping. 

Although the primal-dual error and the gap estimator coincide at both the continuous and the discrete levels, we cannot necessarily expect the rate of decay of the \textit{discrete} primal-dual error $\rho_{tot,h}^2(\Pi_h^{cr} u,\Pi_h^{rt} z)$ as in \eqref{eq:apriori_bound} to coincide with that of the \textit{continuous} estimator $\eta_{gap}^2(\overline{u}_h,z_h)$. Indeed, the term $\eta_{gap,2,T}^2$ in \eqref{eq:def_local_eta_gap_2} can be written as:
\[
\left( \mathrm{div} \, z_h + f, \eta(\mathrm{div} \, z_h) - \overline{u}_h \right)_T = \left( \mathrm{div} \, z_h + f_h, \eta(\mathrm{div} \, z_h) - \overline{u}_h \right)_T + \left(f - f_h, \eta(\mathrm{div} \, z_h) - \overline{u}_h \right)_T.
\]
Therefore, the difference $f-f_h$ may introduce a lower-order error term that dominates the decay of $\eta_{gap}^2$. Based on these observations, we can consider a local flux correction that reduces the effect of the difference between $f$ and its projection, so that the local estimator \eqref{eq:def_local_eta_gap_2} is closer to its discrete counterpart \eqref{eq:dcr_gap}.

We denote this correction by $r_h$ and, on each $T\in\mathcal{T}_h$, seek $r_h$ such that
\begin{equation} \label{eq:local_problem}
    -\mathrm{div}\,r_h = \Pi_{h,1}(f-f_h) \enskip \text{in }T, \quad r_h \cdot n = 0 \enskip \text{on }\partial T,
\end{equation}
where $\Pi_{h,1}$ is the $L^2$ projection onto the space of piecewise linear functions $\mathcal{L}^1(\mathcal{T}_h)$. 
Then, we consider the \textit{flux-corrected} estimator:
\begin{equation} \label{eq:eta_local_corrected}
  \widehat{\eta}_{gap,T}^2(\overline{u}_h,z_h; r_h) := \eta_{gap,T}^2(\overline{u}_h,z_h + r_h),
\end{equation}
that is,
\begin{equation}
    \widehat{\eta}_{gap,T}^2(\overline{u}_h,z_h; r_h) = \dfrac{1}{2} \left\| \nabla\overline{u}_h - z_h-r_h \right\|_{L^2(T)}^2 + \left( \mathrm{div} \, (z_h+r_h) + f, \eta(\mathrm{div} \, (z_h+r_h)) - \overline{u}_h \right)_T.
\end{equation}
At least formally, this gives
\[
\begin{aligned}
    \left( \mathrm{div} \, (z_h+r_h) + f, \eta(\mathrm{div} \, (z_h+r_h)) - \overline{u}_h \right)_T \approx \left( \mathrm{div} \, z_h + f_h, \eta(\mathrm{div} \, (z_h+r_h)) - \overline{u}_h \right)_T,
\end{aligned}
\]
so that the primal-dual error $\rho_{tot,h}^2$ and the flux-corrected estimator $\widehat{\eta}_{gap}^2$ can decay at the same rate.

Since $f_h = \Pi_h f$, the right-hand side has zero mean on each $T$, so \eqref{eq:local_problem} admits a solution (albeit not a unique one). Furthermore, the problem can be solved so that $r_h$ has an explicit expression. Writing $r_h = \nabla \varphi_h$ in the weak sense, we consider the saddle-point problem: find $(r_h,\varphi_h) \in \mathcal{RT}^1(T) \times \mathbb{P}^1(T)$ such that $r_h \cdot n = 0$ on $\partial T$ and:
\begin{subequations} \label{eq:mixed_problem}
    \begin{align}
        (r_h,s_h)_T + (\varphi_h, \mathrm{div}\,s_h)_T &= 0,\\
        (\psi_h, \mathrm{div}\,r_h)_T &= -(f-f_h,\psi_h)_T,
    \end{align}
\end{subequations}
for all $(s_h,\psi_h) \in \mathcal{RT}^1(T) \times \mathbb{P}^1(T)$ such that $s_h \cdot n = 0$ on $\partial T$. The standard Babu\v{s}ka--Brezzi theory guarantees the existence and uniqueness (up to a constant for $\varphi_h$) of a solution to this problem, as well as stability for the $\mathcal{RT}^1(T) \times \mathbb{P}^1(T)$ pair \cite{Gatica2014}. In particular, the component $r_h$ of the solution to \eqref{eq:mixed_problem} can be characterized exactly on $T$ via its DOFs. On a $d$-simplex, $\mathcal{RT}^1(T)$ has $d(d+2)$ DOFs, of which $d(d+1)$ are face moments, and the remaining $d$ DOFs are interior moments. Because of the zero-flux boundary condition, all $d(d+1)$ face moments vanish, so only the $d$ interior moments can be nonzero; they are given by
\begin{equation}
    \int_T r_h \, dx = \int_T f(x)(x-x_T) \, dx,
\end{equation}
where $x_T$ is the barycenter of the cell $T$.

Once a local indicator has been computed, adaptive refinement proceeds using D\"orfler marking, followed by newest-vertex bisection, as in \cite[Algorithm 6.3]{BartelsKaltenbach25b}.

\subsection{Verification of a priori estimates}
\label{sec:verification_a_priori}

We first verify the theoretical results obtained in Section \ref{sec:discrete_problem} using a pair of numerical experiments in two dimensions. 

Given an exact solution $u \in K$, we consider the primal-dual error $\rho_{tot,h}^2(\Pi_h^{cr} u, \Pi_h^{rt} z)$ (with $z=\nabla u$) as the primary measure of error in the numerical algorithm. We measure this with respect to the total number of degrees of freedom (DOFs) $N = |\mathcal{S}^{1,\mathrm{cr}}(\mathcal{T}_h)| + |\mathcal{T}_h|$ corresponding to the combined number of DOFs for the Crouzeix--Raviart approximation $u_h$ and the Lagrange multiplier $\lambda_h$.

\noindent \textbf{Example 1.} Let $\Omega = (0,1)^2$, $\chi = 0$, $\xi=2$, and choose the source term $f$ and boundary data $u_D$ such that the exact solution is given by:
\begin{equation}
    u(x) = \begin{cases}
        0,              &0 \leq x_1 \leq 1/4, \\
        (4x_1-1)^4,       &1/4 \leq x_1 \leq 1/2, \\
        2 - (4x_1-3)^4,   &1/2 \leq x_1 \leq 3/4, \\
        2,              &3/4 \leq x_1 \leq 1,
    \end{cases}
\end{equation}
and $0 \leq x_2 \leq 1$. To force contact zones on the strips $\{x_1 \leq 1/4\}$ and $\{x_1 \geq 3/4\}$, we define:
\[
\lambda = -10 \,  \mathds_{\{x_1 \leq 1/4\}} + 10 \, \mathds_{\{x_1 \geq 3/4\}}.
\]
Hence, the source term can be computed as $f = -\Delta u + \lambda$. As for the parameter $c^*$ in Algorithm \ref{alg:pdas}, we consider $c^*=10$.
\begin{figure}[t]
    \centering
    \begin{subfigure}[t]{0.9\textwidth}
        \centering
        \includegraphics[width=\textwidth]{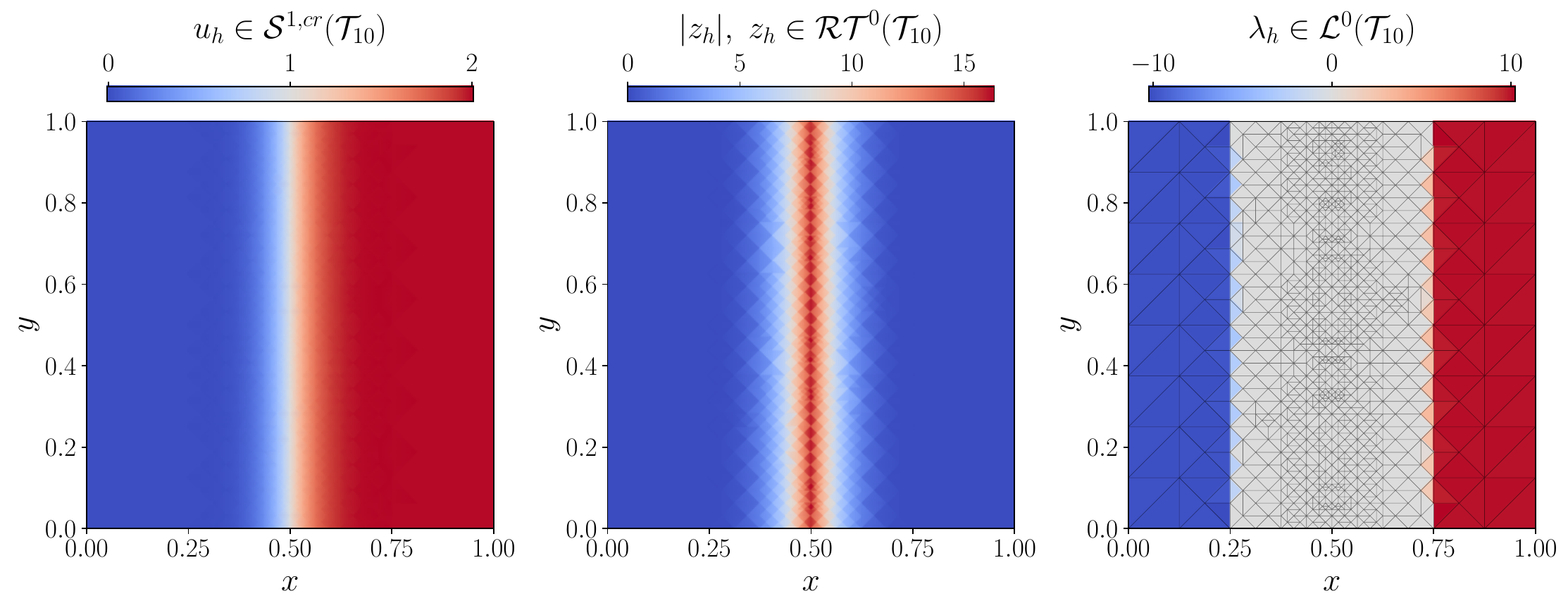}
    \end{subfigure}
    \par\medskip
    \begin{subfigure}[t]{0.9\textwidth}
        \centering
        \includegraphics[width=\textwidth]{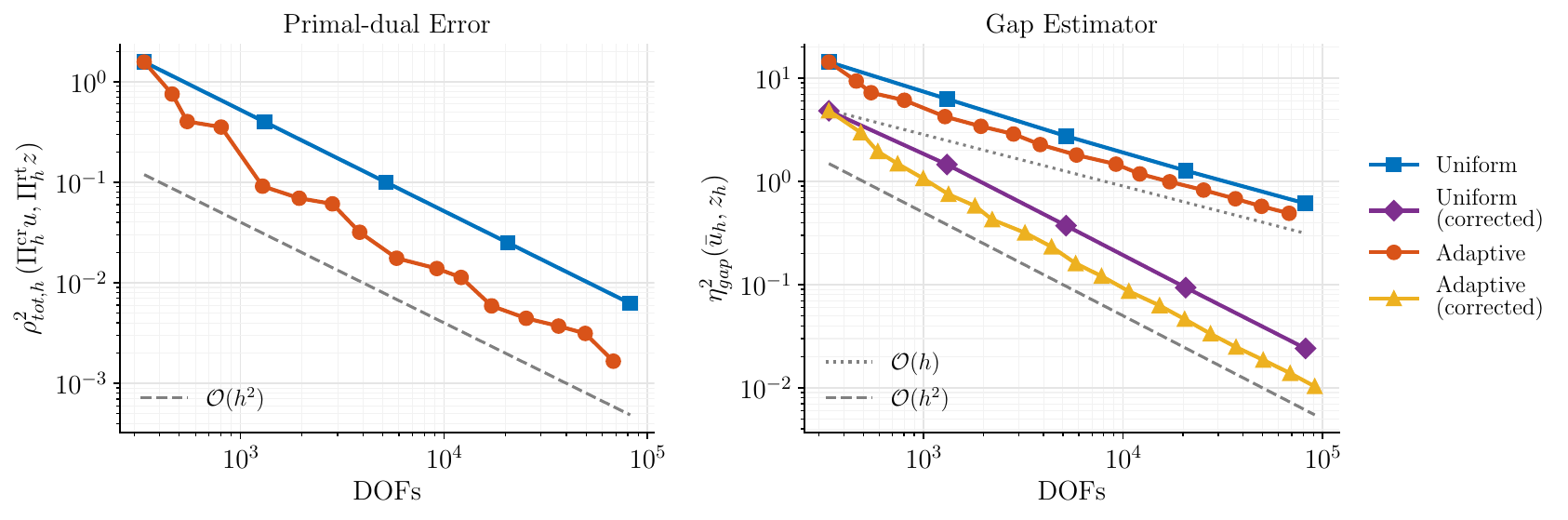}
    \end{subfigure}
    \caption{Numerical results for Example 1: solution at the 10th adaptive refinement step (top row), primal-dual error (bottom left), and gap estimator (bottom right).\label{fig:example_1}}
\end{figure}

In Figure \ref{fig:example_1}, we portray one of the computed approximations for this example, as well as the error and estimator behaviors. We first notice that adaptive refinement yields lower errors than uniform refinement. Furthermore, the primal-dual error decays as $\mathcal{O}(h^2)$, as expected from Theorem \ref{thm:disc-apriori}, given that $u,\chi,\xi \in H^2(\Omega)$. In terms of the gap estimator, we observe $\mathcal{O}(h)$ decay for the uncorrected estimator \eqref{eq:eta_local} and $\mathcal{O}(h^2)$ for the corrected version \eqref{eq:eta_local_corrected}, consistent with the fact that $f \neq f_h$.

\noindent \textbf{Example 2.} Let $\Omega = (-1,1)^2 \, \setminus \, [0,1) \times (-1,0]$ and consider the exact solution (written in polar coordinates):
\begin{equation}
u(r,\theta) =  r^{2/3} \sin \left(\frac{2\theta}{3} \right), \quad 0 \leq \theta \leq \frac{3\pi}{2}.
\end{equation}
Furthermore, consider the obstacles:
\[
\chi = u - \mathrm{dist}\left(\cdot,B_R(-0.5,-0.5)\right), \quad \xi = u + \mathrm{dist}\left(\cdot,B_R(0.5,0.5)\right),
\]
where $B_R(\tilde{x})$ is the ball of radius $R=0.3$ centered at the chosen $\tilde{x}\in \mathbb{R}^2$, and define the Lagrange multiplier as:
\[
\lambda = -5 \, \mathds_{B_R(-0.5,-0.5)} + 5 \, \mathds_{B_R(0.5,0.5)}.
\]
As before, the source term is given by $f = -\Delta u + \lambda = \lambda$ ($u$ is harmonic in $\Omega$), and we take $c^*=10$ in Algorithm \ref{alg:pdas}.

\begin{figure}[t]
    \centering
    \begin{subfigure}[t]{0.95\textwidth}
        \centering
        \includegraphics[width=\textwidth]{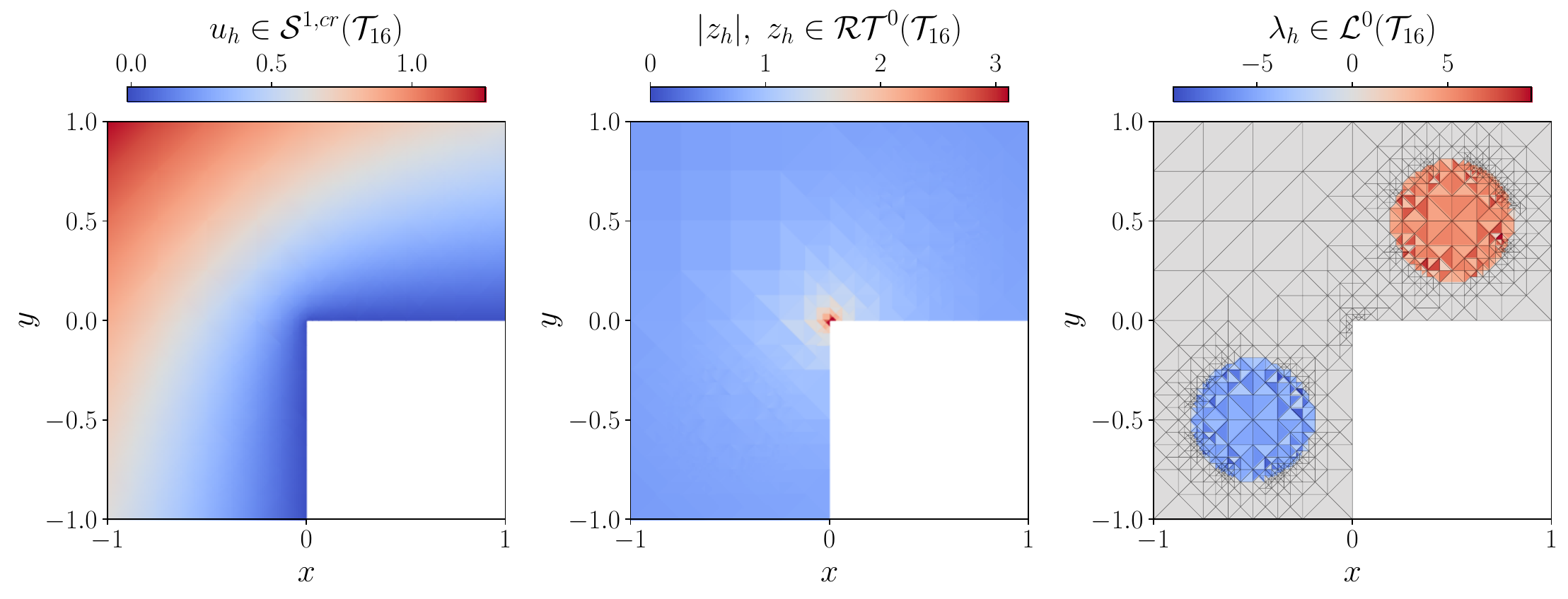}
    \end{subfigure}
    \par\medskip
    \begin{subfigure}[t]{0.95\textwidth}
        \centering
        \includegraphics[width=\textwidth]{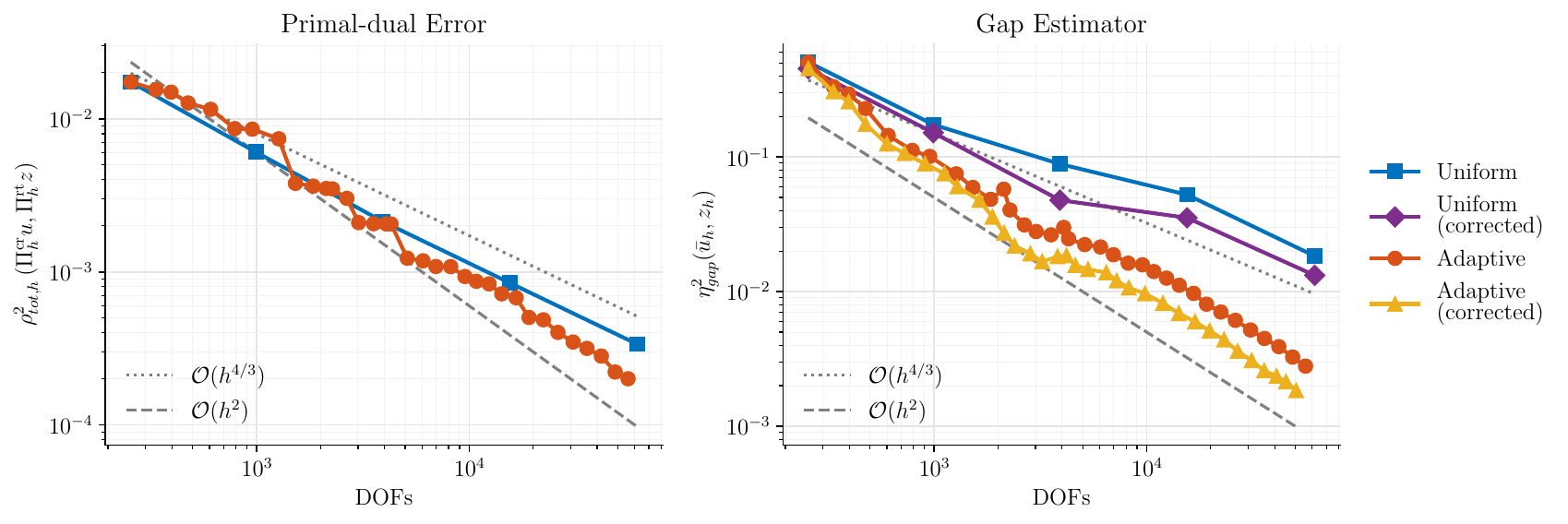}
    \end{subfigure}
    \caption{Numerical results for Example 2: solution at the 16th adaptive refinement step (top row), primal-dual error (bottom left), and gap estimator (bottom right).\label{fig:example_2}}
\end{figure}

The results for this experiment are shown in Figure~\ref{fig:example_2}. Under uniform refinement, we observe a decay of order $h^{4/3}$ for the squared primal-dual error and both squared gap estimators. The observed rate for the primal-dual error is consistent with Theorem~\ref{thm:disc-apriori}. Indeed, $u \in H^{1+s}(\Omega)$ for every $s<2/3$. Moreover, since the gradients of the distance functions have jumps across the boundaries of the respective balls, we have
$u-\chi,\xi-u \in H^{1+t}(\Omega)$ for every $t<1/2$.
Taking $s=2/3-\varepsilon$, with $0<\varepsilon<1/6$, and $t=1/3$
in Theorem~\ref{thm:disc-apriori} yields
\[
\rho_{\mathrm{tot},h}^2
(\Pi_h^{\mathrm{cr}}u,\Pi_h^{\mathrm{rt}}z)
\leq C_\varepsilon h^{4/3-2\varepsilon}.
\]%"}

These results also show that the optimal decay $\mathcal{O}(h^2)$ is recovered by adaptive refinement with either of the two estimators $\eta_{gap}^2$ and $\widehat{\eta}_{gap}^2$. Note that, although $f$ is piecewise constant, the mismatch between the triangular mesh and the circles that define the contact zones (see the plot for $\lambda_h$ in Figure \ref{fig:example_2}) creates regions of the mesh in which $f\neq f_h$, which leads to a correction term $r_h \neq 0$. This does not affect the convergence rate of any of the estimators.

\subsection{A benchmark experiment}

We explore the performance of our adaptive algorithm with an example previously used in \cite{KarkkainenEtal2003, WangCheng2008, ZossoEtAl2017} and other related works. More precisely, we consider $\Omega = (0,1)^2$, $u_D=0$, the obstacles $\chi(x) = -\mathrm{dist}(x,\partial \Omega)$, $\xi(x) = 0.2$, and the source term:
\[
f(x) = \begin{cases}
    300, &\text{if } x \in S:= \left\{ x \in \Omega: |x_1-x_2| \leq 0.1 \ \text{and} \ x_1 \leq 0.3 \right\},\\
    -70 \exp(x_2) g(x_1), &\text{if } x_1 \leq 1 - x_2 \ \text{and} \ x \notin S,\\
    15 \exp(x_2) g(x_1), &\text{if } x_1 > 1-x_2 \ \text{and} \ x \notin S,
\end{cases}
\]
with
\[
g(t) = \begin{cases}
    6t,            &0 \leq t \leq 1/6,\\
    2(1-3t),       &1/6 < t \leq 1/3, \\
    6(t-1/3),      &1/3 < t \leq 1/2, \\
    2(1-3(t-1/3)), &1/2 < t \leq 2/3, \\
    6(t-2/3),      &2/3 < t \leq 5/6, \\
    2(1-3(t-2/3)), &5/6 < t \leq 1.
\end{cases}
\]
Unlike the previous two examples, we take $c^*=100$ in Algorithm \ref{alg:pdas}, since smaller values of $c^*$ did not lead to convergence.

\begin{figure}[t]
    \centering
    \begin{subfigure}[t]{0.95\textwidth}
        \centering
        \includegraphics[width=\textwidth]{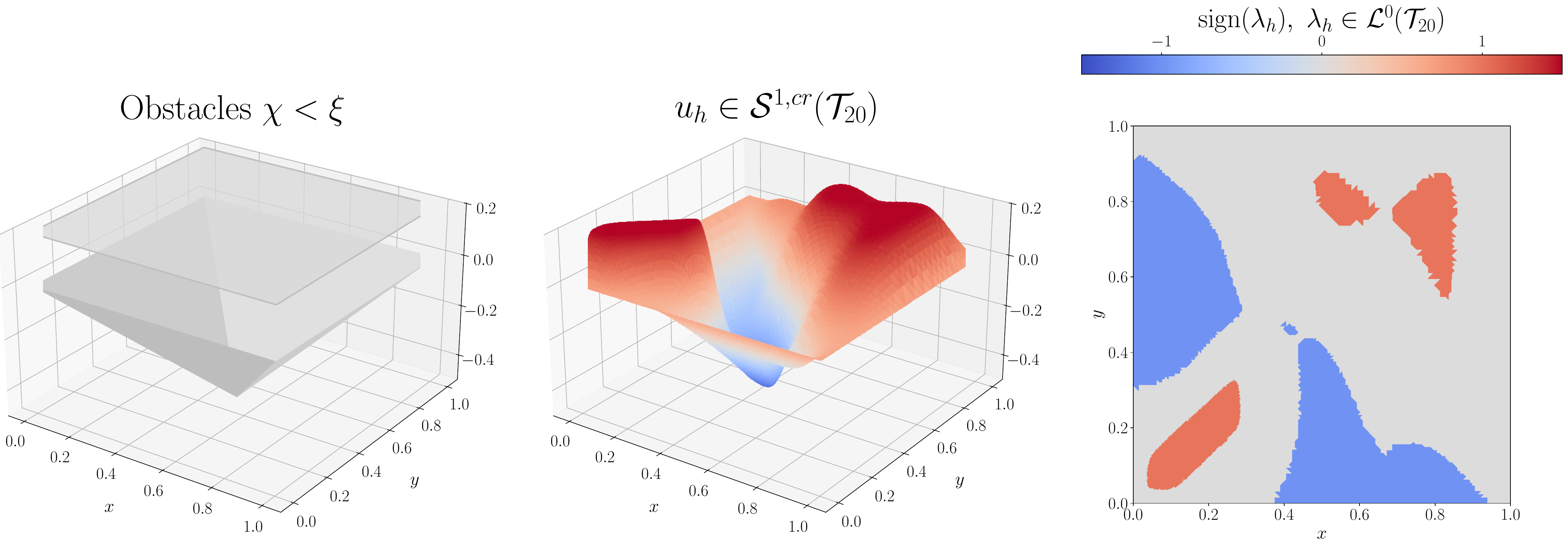}
    \end{subfigure}
    \par\medskip
    \begin{subfigure}[t]{0.95\textwidth}
        \centering
        \includegraphics[width=\textwidth]{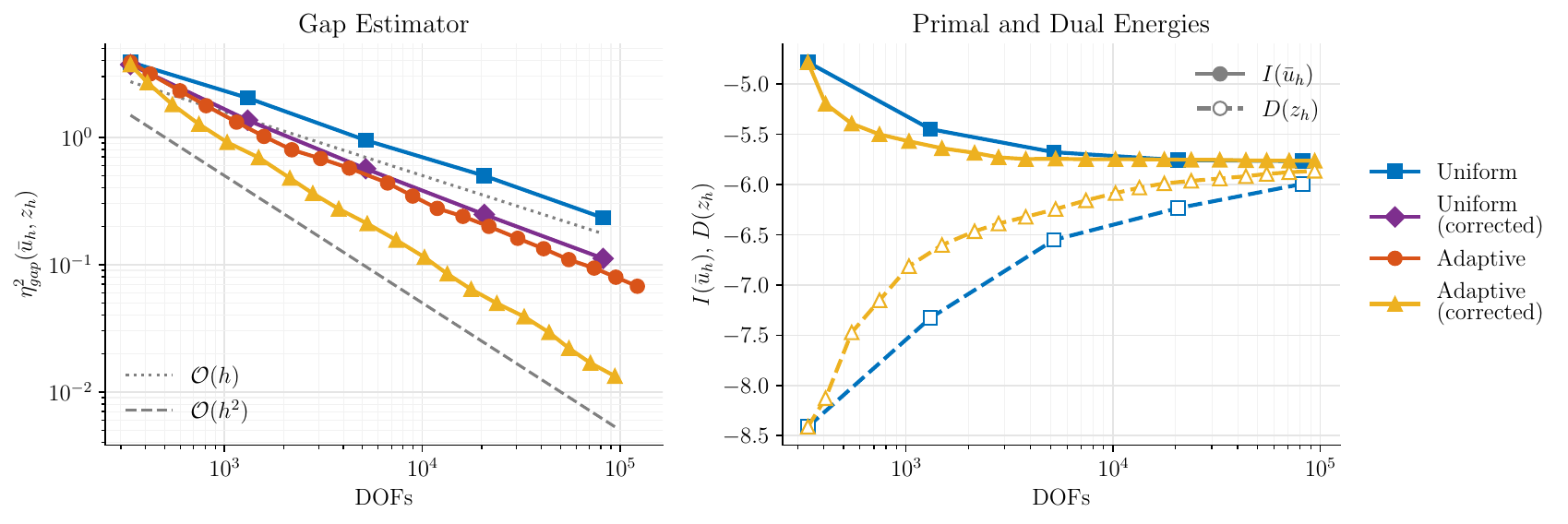}
    \end{subfigure}
    \caption{Numerical results for the benchmark experiment: obstacles, solution at the 20th adaptive refinement step, and contact zones (top row), gap estimator (bottom left), and primal and dual energies (bottom right). The primal and dual energies obtained with the ``Adaptive'' and ``Adaptive (corrected)'' strategies overlap, so only the latter are shown.\label{fig:example_3}}
\end{figure}

\begin{figure}[t]
    \centering
    \includegraphics[width=\textwidth]{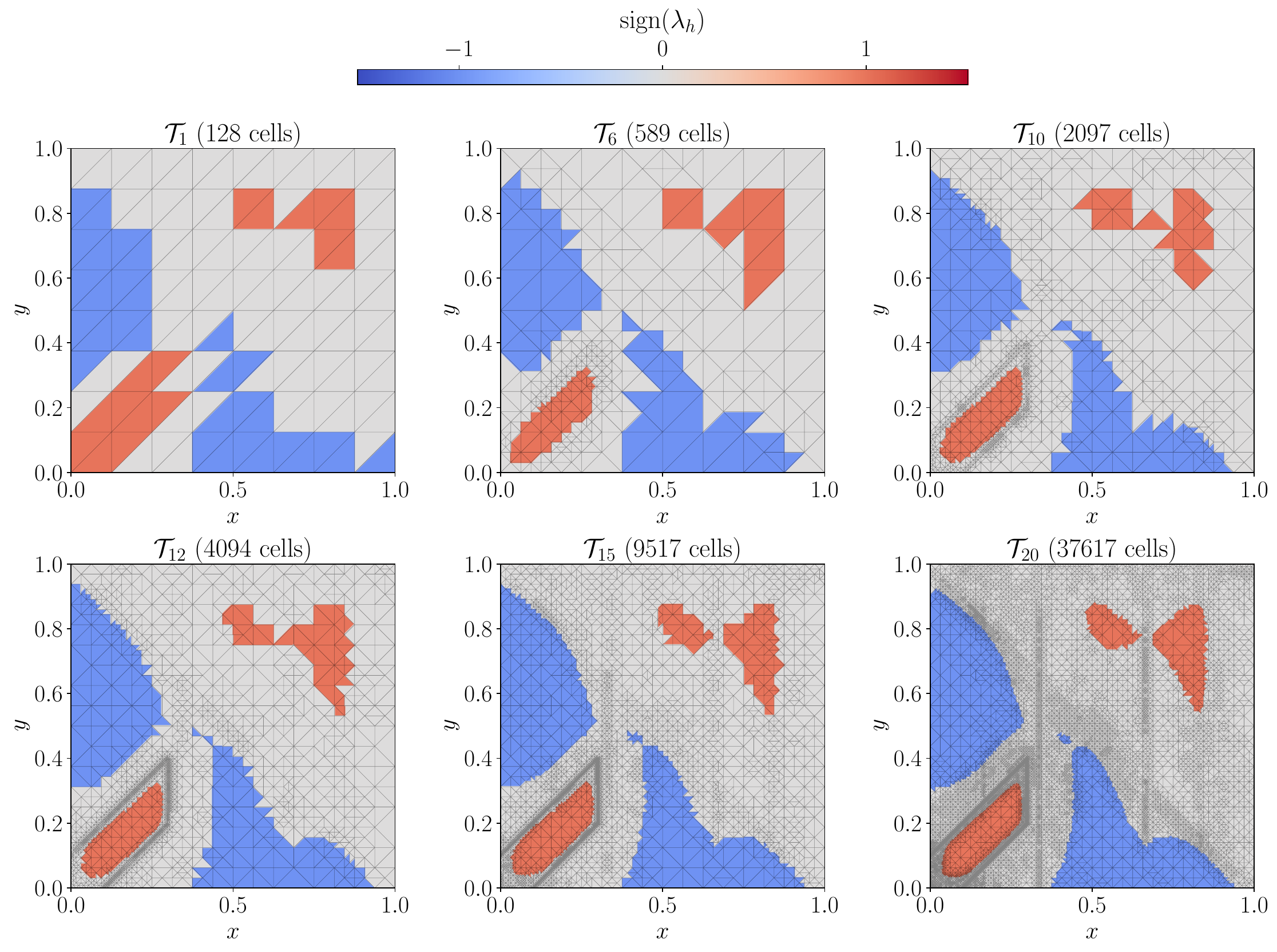}
    \caption{Contact zones through adaptively refined meshes in the benchmark experiment.\label{fig:example_3_meshes}}
\end{figure}

We show the results of our simulations in Figure \ref{fig:example_3}, along with a sequence of refinements for this experiment in Figure \ref{fig:example_3_meshes}. In particular, we notice good agreement between the computed contact zones (characterized by $\mathrm{sign}(\lambda_h)$) and those in \cite{KarkkainenEtal2003}. Furthermore, the use of the corrected estimator \eqref{eq:eta_local_corrected} yields an $\mathcal{O}(h^2)$ decay of the gap estimator and a faster decrease in the energy difference $I(\overline{u}_h) - D(z_h)$ (bottom right of Figure \ref{fig:example_3}).

\begin{figure}[h!]
    \centering
    \includegraphics[width=0.32\linewidth]{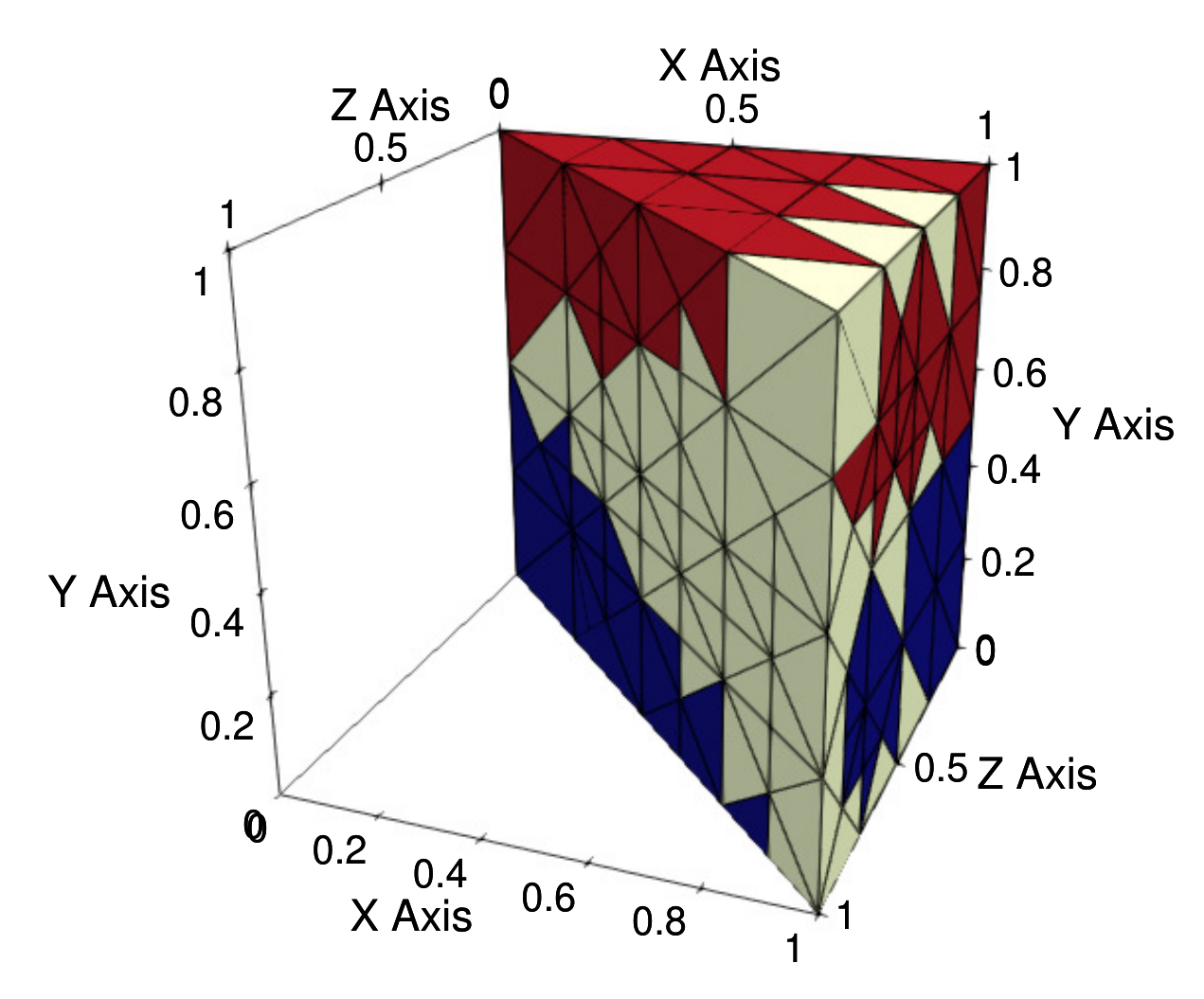}
    \includegraphics[width=0.32\linewidth]{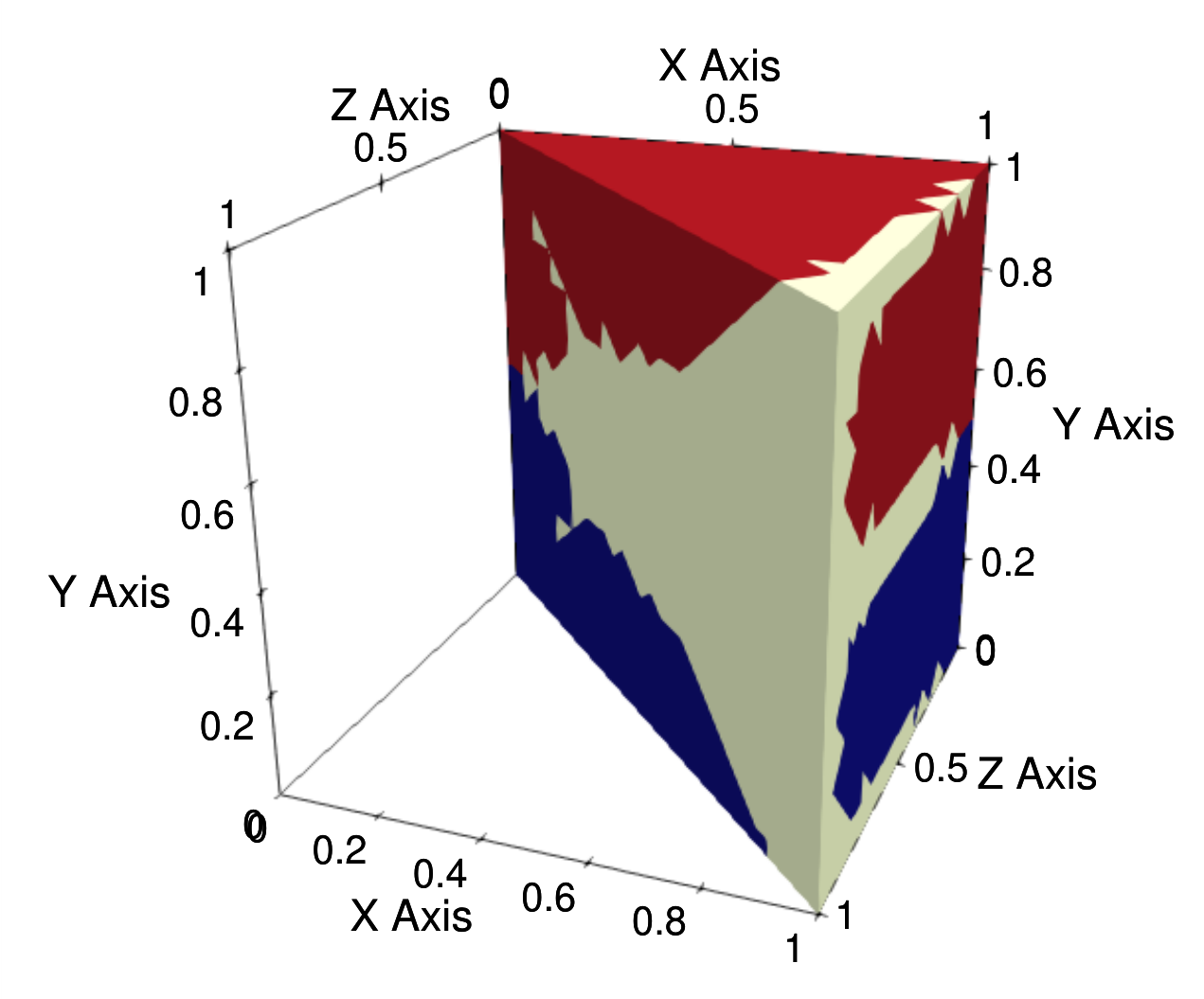}
    \includegraphics[width=0.32\linewidth]{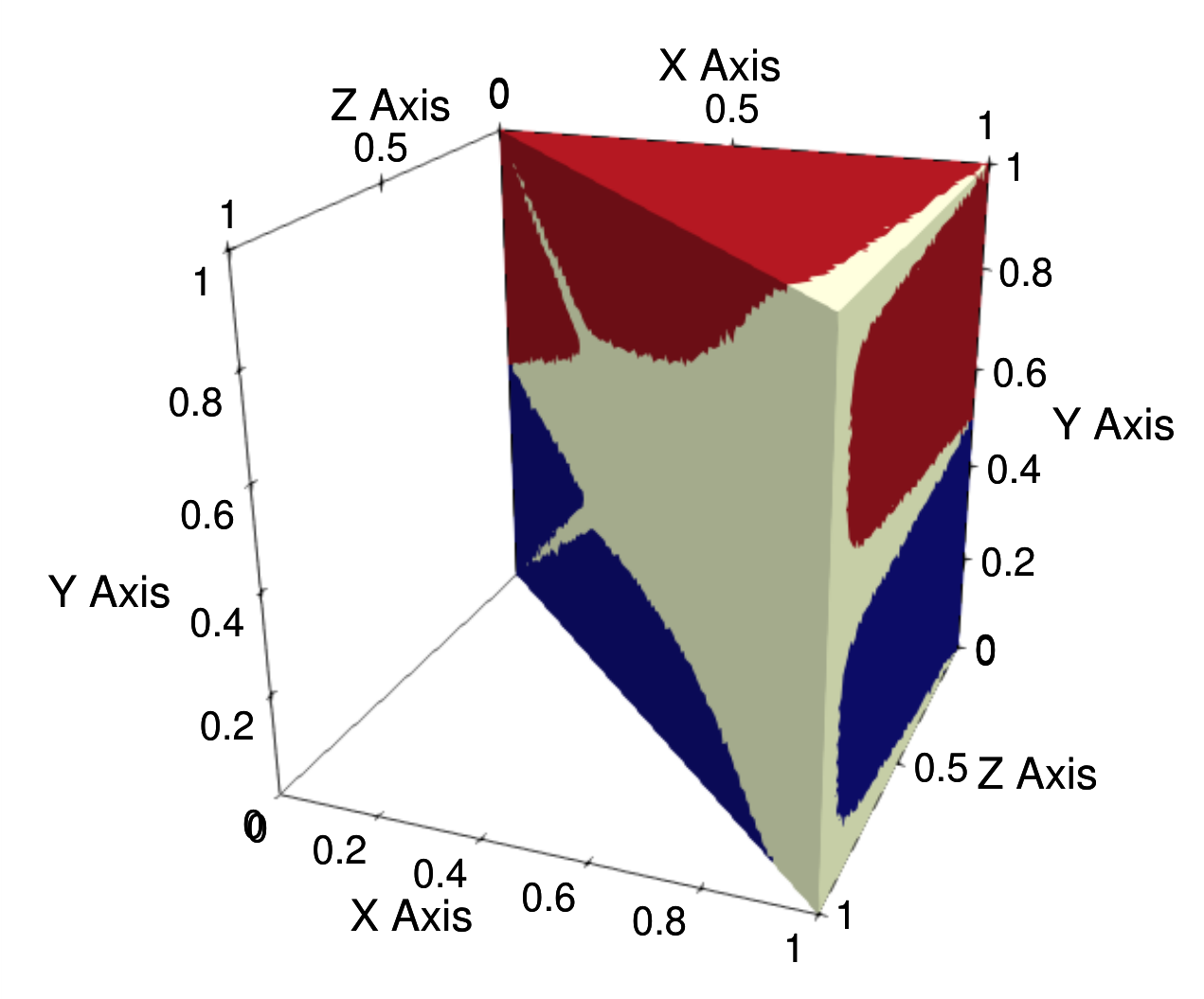}
    \caption{Contact sets (red: upper, blue: lower, gray: no contact) for the 3D experiment at the first (left), fifth (middle), and tenth (right) refinement steps. The domain is shown clipped at the plane $x_1=x_3$. \label{fig:3D_example}}
\end{figure}

\subsection{A 3D experiment}

Finally, we apply the developed framework to a three-dimensional problem, inspired by results of \cite{KarkkainenEtal2003}. We consider $\Omega = (0,1)^3$, $u_D=0$ on $\partial \Omega$, the obstacles
\[
\chi(x) = -x_3 \, \mathrm{dist}\big((x_1,x_2),\partial (0,1)^2\big), \quad \xi(x) = x_3 \, \mathrm{dist}\big((x_1,x_2),\partial (0,1)^2\big),
\]
and a source term $f = -10 \, \mathds_{\{x_2 \leq 1/2\}} + 10 \, \mathds_{\{x_2 > 1/2\}}$. As for the parameter $c^*$ in Algorithm \ref{alg:pdas}, we simply take $c^*=10$.

Starting from a mesh of 384 tetrahedra and 1,248 DOFs, we  perform 10 steps of adaptive refinement, ending with 
1,284,312 tetrahedra and 3,865,891 DOFs. While the coarsest solution was computed in 8 Newton iterations, the finest one required 31 Newton iterations. This is expected: finer meshes may require more PDAS iterations, and Algorithm \ref{alg:pdas} was started from $(U^0,\Lambda^0) = (0,0)$ with all cells inactive (i.e., a ``cold start''). However, when we initialized the active and inactive sets (as well as the initial solution) using information from the previous refinement (i.e., a ``warm start''), none of the adaptive steps required more than 7 Newton iterations. We portray some of the approximations to the contact sets in Figure \ref{fig:3D_example}. The clip at the plane $x_1=x_3$ shows good agreement with the results from \cite{KarkkainenEtal2003}.

\subsection*{Data availability}

The computational implementation of this framework, including the numerical examples shown here, is available at \url{https://github.com/javieralmonacid/pdaslib}. We expect to continue updating this repository with new problems that can benefit from this primal-dual framework.

\subsection*{Acknowledgments}
The authors would like to thank Alex Kaltenbach (Technische Universit\"at Berlin) for the enlightening discussions and constructive comments that improved the results presented in this work. We would also like to acknowledge the use of GPT-6.3 Astra to refine and improve the efficiency of the code. Its correctness has been carefully verified by the authors throughout the development of this work.

\appendix

\section{Density Result}

The explicit dual functional \eqref{eq:cts_dual} requires $\sup_{v\in K}(g,v)_\Omega$ for $g\in L^2(\Omega)$. Over the set $K_{L^2}$ below, this supremum can be computed pointwise, by choosing at a.e.\ $x\in\Omega$ the obstacle value that maximizes $g(x)\,w(x)$, which gives \eqref{eq:eta_def}. This interchange of supremum and integral holds on decomposable spaces such as $L^2(\Omega)$ \cite{Rockafellar68}. The space $H^1(\Omega)$ is not decomposable, so the interchange cannot be applied to $K$ directly. The following lemma shows that replacing $K$ by $K_{L^2}$ does not change the supremum.
\begin{lemma}\label{lem:density_k_into_K_L^2} Set $K_{L^2}:=\{w\in L^2(\Omega):\chi \leq w\leq \xi\quad\text{a.e. in }\Omega\}$. Then $K$ is dense in $K_{L^2}$ with respect to the $L^2(\Omega)$-norm.   
\end{lemma}
\begin{proof}
    Let $w\in K_{L^2}$ and $\epsilon >0$. Choose $\varphi\in C_c^\infty(\Omega)$ with $\|\varphi-w\|_{L^2(\Omega)}\leq \epsilon/2$ and set $w_\epsilon:=\max\{\chi,\min\{\xi,\varphi\}\}$, then $w_\epsilon\in H^1(\Omega)$, and $\chi\leq w_\epsilon\leq \xi$ a.e.. Since this is the projection onto $[\chi(x),\xi(x)]$ for a.e. $x\in \Omega$, then it is $1$-Lipschitz, therefore $|w_\epsilon-w|\leq |\varphi-w|$ a.e. and consequently 
    $$\|w_\epsilon-w\|_{L^2(\Omega)}\leq \epsilon/2.$$ Note that $w_\epsilon$ may not verify the trace condition. Fix $v_0\in K$ and consider $\Omega_1\subset \Omega_2\subset...\subset\Omega_n$ as $\Omega_n=\{x\in \Omega : \operatorname{dist}(x,\partial\Omega)>1/n\}$ and let $\zeta_n\in C_c^\infty(\Omega)$ satisfy $0\leq \zeta_n\leq 1$ and $\zeta_n=1$ in $\Omega_n$. Set $v_n:=\zeta_n w_\epsilon+(1-\zeta_n)v_0$, then $v_n\in H^1(\Omega)$, and $v_n-v_0=\zeta_n(w_\epsilon-v_0)\in H_0^1(\Omega)$, so $v_n=u_D$ on $\partial\Omega$. Moreover, $v_n(x)$ is a convex combination of two numbers in $[\chi(x),\xi(x)]$, so $v_n\in K$. Finally, since $v_n-w=\zeta_n(w_\epsilon-w)+(1-\zeta_n)(v_0-w)$
    \[\|v_n-w\|_{L^2(\Omega)}\leq \|\zeta_n(w_\epsilon-w)\|_{L^2(\Omega)}+\|(1-\zeta_n)(v_0-w)\|_{L^2(\Omega)}\leq \epsilon/2+\|v_0-w\|_{L^2(\Omega\setminus\Omega_n)},\]
    and the last term tends to zero as $n\to\infty$ because $v_0-w\in L^2(\Omega)$ and $|\Omega\setminus\Omega_n|\to0$. Hence, $\|v_n-w\|_{L^2(\Omega)}\leq\epsilon$ for $n$ large enough, which proves density.
\end{proof}

\section{Primal-dual active set method} \label{app:pdas}

\setcounter{algorithm}{0}
\renewcommand{\thealgorithm}{\thesection\arabic{algorithm}}

Let $\{\varphi_j\}_{j=1}^N$ be a nodal basis of $\mathcal{S}_0^{1,cr}(\mathcal{T}_h)$ and $L = |\mathcal{T}_h|$ be the number of elements in the triangulation. Fix an enumeration of the triangulation $\mathcal{T}_h = \{T_1,\dots,T_L\}$. Define:
\begin{subequations}
    \begin{gather}
        A_{jk} = (\nabla_h \varphi_k, \nabla_h \varphi_j), \quad
        B_{ij} = (\Pi_h \varphi_j)\big|_{T_i} = \dfrac{1}{|T_i|} \int_{T_i} \varphi_j \, dx, \quad 
        M = \mathrm{diag}(|T_i|)_{i=1}^L, \\
        \bar{F}_i = \dfrac{1}{|T_i|} \int_{T_i} f\, dx, \quad
        \Chi_i = \chi_h\big|_{T_i}, \quad
        \Xi_i = \xi_h \big|_{T_i}.
    \end{gather}
\end{subequations}
For a set of indices $\mathcal A\subset\{1,\dots,L\}$, let $I_{\mathcal A}\in\mathbb R^{L\times L}$
denote the diagonal matrix with $(I_{\mathcal A})_{ii}=1$ if $i\in\mathcal A$ and $(I_{\mathcal A})_{ij}=0$ otherwise,
so that $I_{\mathcal A}+I_{\{1,\dots,L\}\setminus\mathcal A}=I_L$, where $I_L$ is the $L \times L$ identity matrix.
The KKT system \eqref{eq:KKT} can be written as the following mixed linear complementarity problem: find $(U,\Lambda) \in \R^N \times \R^L$ such that
\begin{equation}
    AU + B^\top M \Lambda = B^\top M \bar{F}, \quad \Chi \leq BU \leq \Xi,
\end{equation}
and for every $i=1,\dots,L$,
\begin{equation}
    \Lambda_i \leq 0 \enskip \text{if} \enskip (BU)_i = \Chi_i, \quad 
    \Lambda_i \geq 0 \enskip \text{if} \enskip (BU)_i = \Xi_i, \quad
    \Lambda_i = 0 \enskip \text{if} \enskip \Chi_i < (BU)_i < \Xi_i.
\end{equation}
Note that $\Lambda_i=0$ cannot occur together with $(BU)_i = \Chi_i = \Xi_i$ if $\inf\{\xi_h-\chi_h\}>0$. In Algorithm \ref{alg:pdas}, we describe the primal-dual active set method for this problem. We refer the reader to \cite{KarkkainenEtal2003} for more information on the convergence of this algorithm. 

Unlike the single-obstacle case, the iterates for the double obstacle problem (Algorithm \ref{alg:pdas}) retain a dependence on the parameter $c$ beyond the first iteration, so some care is needed in choosing it. Specifically, it is preferable to avoid direct transitions between $\mathcal{A}_-^k$ and $\mathcal{A}_+^k$ (that is, without passing through the inactive set $\mathcal{I}^k$), since such transitions may affect the robustness of the method. As observed in \cite{BlankGarckeSarbuStyles2013,KarkkainenEtal2003}, sufficiently large values of $c$ tend to prevent such transitions. Following \cite{BlankGarckeSarbuStyles2013}, we therefore take
\begin{equation}
    c = \dfrac{c^*}{p_{\min}^2}, \quad p_{\min} = \min_{T \in \mathcal{T}_h} \, |T|, \quad c^* > 1.
\end{equation}

\begin{algorithm}[t]
\caption{Primal-dual active set method for the discrete double obstacle problem}
\label{alg:pdas}
\begin{algorithmic}[1]
\Require $A\in\mathbb R^{N\times N}$, $B\in\mathbb R^{L\times N}$, $M\in\mathbb R^{L\times L}$, $\bar F\in\mathbb R^{L}$, obstacles $\Chi,\Xi\in\mathbb R^{L}$, parameter $c>0$, tolerance $\varepsilon_{\mathrm{stop}}$, maximum number of iterations $k_{\max}$, initial guess $(U^0,\Lambda^0)\in\mathbb R^N\times\mathbb R^L$ (e.g.\ $(0,0)$)
\State $k\gets 0$, \quad $\delta\gets+\infty$
\While{$\delta>\varepsilon_{\mathrm{stop}}$ \textbf{and} $k<k_{\max}$}
  \State $\mathcal A_-^k\gets\{\, i : \Lambda_i^k + c\big((BU^k)_i - \Chi_i\big) < 0 \,\}$
  \State $\mathcal A_+^k\gets\{\, i : \Lambda_i^k + c\big((BU^k)_i - \Xi_i\big) > 0 \,\}$
  \State $\mathcal I^k\gets\{1,\dots,L\}\setminus(\mathcal A_-^k\cup\mathcal A_+^k)$
  \State Solve for $(U^{k+1},\Lambda^{k+1})\in\mathbb R^N\times\mathbb R^L$:
  \begin{equation} \label{eq:pdas_system}
      \begin{bmatrix} A & B^\top M\\ (I_{\mathcal A_-^k}+I_{\mathcal A_+^k})B & I_{\mathcal I^k}\end{bmatrix}
    \begin{pmatrix}U^{k+1}\\ \Lambda^{k+1}\end{pmatrix}
    =\begin{pmatrix}B^\top M\bar{F}\\ I_{\mathcal A_-^k}\Chi+I_{\mathcal A_+^k}\Xi\end{pmatrix}
  \end{equation}
  \State $\delta\gets|U^{k+1}-U^k|_{H^1(\mathcal{T}_h)}$
  \State $k\gets k+1$
\EndWhile
\State \Return $(U^k,\Lambda^k)$
\end{algorithmic}
\end{algorithm}

%\bibliographystyle{aomplain}
%\bibliographystyle{abbrvnat} % For IMA
%\bibliography{references}
% Bibliography embedded from references.bib (generated by BibTeX with aomplain.bst)
\small
\providecommand{\bysame}{\leavevmode\hbox to3em{\hrulefill}\thinspace}
\providecommand{\noopsort}[1]{}
\providecommand{\mr}[1]{\href{http://www.ams.org/mathscinet-getitem?mr=#1}{MR~#1}}
\providecommand{\zbl}[1]{\href{http://www.zentralblatt-math.org/zmath/en/search/?q=an:#1}{Zbl~#1}}
\providecommand{\jfm}[1]{\href{http://www.emis.de/cgi-bin/JFM-item?#1}{JFM~#1}}
\providecommand{\arxiv}[1]{\href{http://www.arxiv.org/abs/#1}{arXiv~#1}}
\providecommand{\doi}[1]{\url{https://doi.org/#1}}
\providecommand{\MR}{\relax\ifhmode\unskip\space\fi MR }
\providecommand{\MRhref}[2]{%
  \href{http://www.ams.org/mathscinet-getitem?mr=#1}{#2}
}
\providecommand{\href}[2]{#2}

\end{document}